\documentclass{amsart}

\usepackage{amsmath}
\usepackage{graphicx}
\usepackage{amsfonts}
\usepackage{amssymb}
\usepackage[utf8]{inputenc}
\usepackage{fancyhdr}
\usepackage{amsaddr}
\usepackage{fancyvrb}
\usepackage[normalem]{ulem}
\usepackage{enumitem}
\usepackage{longtable}

\usepackage{datetime}
\usepackage{amsthm}
\usepackage{algorithm, caption}
\usepackage[noend]{algpseudocode}
\usepackage{bbm}
\usepackage{xcolor}
\usepackage[hidelinks]{hyperref}
\usepackage{colonequals}
\usepackage{comment}
\usepackage{listings}
\usepackage{tikz}

\usepackage[all]{xy} \SelectTips{eu}{}

\newtheorem{thm}{Theorem}[section]
  \newtheorem{pro}[thm]{Proposition}
  \newtheorem{cor}[thm]{Corollary}
  
  \newtheorem{lem}[thm]{Lemma}

  \theoremstyle{definition}
  \newtheorem{rem}[thm]{Remark}
  
  \newtheorem{defn}[thm]{Definition}
  \newtheorem{exam}[thm]{Example}
  \newtheorem{num}[thm]{}

  \numberwithin{equation}{thm}

  \makeatletter
  \let\c@algorithm\c@thm
  \makeatother

\newcommand{\F}{\mathbb{F}}
\newcommand{\K}{\mathbbm{k}}

\newcommand{\Z}{\mathbb{Z}}

\newcommand{\Q}{\mathbb{Q}}

\newcommand{\tor}{\operatorname{Tor}}

\newcommand{\reg}{\operatorname{reg}}
\newcommand{\Star}[2]{\operatorname{Star}_{#1}(#2)}
\newcommand{\bbar}{\overline}

\newcommand{\m}{\mathfrak{m}}

\newcommand{\cF}{\mathcal{F}}

\newcommand{\cG}{\mathcal{G}}
\newcommand{\cS}{\mathcal{S}}

\newcommand{\ann}{\operatorname{ann}}
\newcommand{\spn}{\operatorname{span}_{\K}}

\newcommand{\cl}{\operatorname{cl}}

\newcommand{\flats}{\mathcal{L}}

\newcommand{\simp}{\operatorname{si}}

\newcommand{\height}{\operatorname{ht}}
\newcommand{\lattice}{L}
\newcommand{\lbot}{\hat{0}}
\newcommand{\ltop}{\hat{1}}

\newcommand{\tagform}[1]{\textnormal{\small(#1)}}
\newcommand{\tagKFlin}{\tagform{KF1}}
\newcommand{\tagKFmax}{\tagform{KF2}}
\newcommand{\tagKFcol}{\tagform{KF3}}

\newcommand{\tagRone}{\tagform{R1}}
\newcommand{\tagRtwo}{\tagform{R2}}
\newcommand{\tagRthree}{\tagform{R3}}

\renewcommand{\geq}{\geqslant}
\renewcommand{\leq}{\leqslant}

\title{Supersolvability and the existence of Koszul filtrations for Orlik--Solomon algebras}
\author{Emily Berghofer, Lisa Nicklasson, Peder Thompson,\\ and Thomas Westerbäck}\author{\vspace{-30pt}}
\address{Mälardalen University}
\email{emily.berghofer@mdu.se}
\email{lisa.nicklasson@mdu.se}
\email{peder.thompson@mdu.se}
\email{thomas.westerback@mdu.se}

\date{\today}

\begin{document}

\begin{abstract}
In 1997 Shelton and Yuzvinsky proved that supersolvable matroids define Orlik--Solomon algebras with the Koszul property. It was recently discovered by Le, Lowen, and McCullough that the converse does not hold. 
In this paper we consider the relationship between the supersolvable property of a simple matroid and a more restricted class of Koszul Orlik--Solomon algebras, namely those having a Koszul filtration. We observe that this restriction is not enough to imply supersolvability. Already for rank three we provide an example of a non-supersolvable matroid with a Koszul filtration. 
Further restricting to monomial Koszul filtrations still need not imply supersolvability of the underlying matroid, which we illustrate by rank four and five examples. 
We show that supersolvability is in fact equivalent to the existence of the smallest possible Koszul filtration: a monomial Gröbner flag.  
For the purpose of understanding these examples, we also develop new algebraic tools for identifying Koszul filtrations.
\end{abstract}
\maketitle

\section{Introduction}\label{sec_intro}
\noindent
There is a rich tradition of interplay between algebra and combinatorics. One facet of this is in how combinatorial properties of a matroid are reflected in the homological behavior of an associated algebra. This connection is embodied particularly nicely in the study of Orlik--Solomon algebras, originally introduced in \cite{OS80} and a subject of sustained interest. An aim of this paper is to continue in this tradition, and to study properties of Orlik--Solomon algebras that characterize combinatorial features of the underlying matroids.

Given a matroid $M$, the Orlik--Solomon algebra $A_M$ is defined as a quotient of an exterior algebra by an ideal determined by the circuits of $M$. One of the most prominent connections between the combinatorics of $M$ and the homological behavior of $A_M$ is the link between supersolvability of $M$ and Koszulness of $A_M$. A matroid is supersolvable if its lattice of flats admits a maximal chain of modular flats, and an algebra is Koszul if its residue field has a linear free resolution. Shelton and Yuzvinsky \cite{SY97} showed that if $M$ is supersolvable, then $A_M$ is Koszul, and asked whether the converse holds. After nearly three decades, Le, Lowen, and McCullough \cite{LLM26} have now shown there are examples of non-supersolvable matroids whose Orlik--Solomon algebras are Koszul. 

In this paper we study how properties of matroids may be reflected in certain types of Koszul filtrations for their Orlik--Solomon algebras. 
Koszul filtrations, introduced in the commutative setting by Conca, Trung, and Valla \cite{CTV2001}, have become an important tool for establishing Koszulness. 
As the existence of a Koszul filtration is in general a stronger property than Koszulness, a natural question then is whether supersolvability of a matroid can be characterized in terms of Koszul filtrations for their Orlik--Solomon algebras. Koszul filtrations consisting of ideals generated by subsets of the variables of $A_M$ retain much of the combinatorial information of $M$. Such Koszul filtrations are called \emph{monomial Koszul filtrations}.
Since supersolvability is characterized by a chain of modular flats, we also consider the stronger notion of a \emph{monomial Gröbner flag}, that is, a monomial Koszul filtration which is itself a chain. We show that monomial Gröbner flags of $A_M$ arise precisely as refinements of maximal chains of modular flats; see Theorems \ref{thm:supersolvable-grobner-flag} and \ref{thm:grobner-flag-m-chain}. As a consequence we obtain the following equivalence.
\begin{thm}[Corollary \ref{cor:supersolvable-iff-monomial-grobner-flag}]
A simple matroid is supersolvable if and only if its Orlik--Solomon algebra admits a monomial Gröbner flag.
\end{thm}
These results refine the characterization of supersolvability in terms of quadratic Gröbner bases due to Björner and Ziegler \cite{BZ91} and Peeva \cite{Pee03} (see also \cite[Theorem 3.7]{LMMP_2025}), and also extend work of Thieu \cite{Thi20}. 

The existence of a general Koszul filtration for $A_M$ is not enough to yield supersolvability of $M$. We illustrate this by a rank three example in Proposition \ref{prop:81pt}, where rank three is the smallest rank for which non-supersolvable matroids exist. On the other hand, in rank three, the existence of a \emph{monomial} Koszul filtration does imply supersolvability:

\begin{thm}[Corollary \ref{cor:monomial-koszul-filtration-implies-supersolvable} and Example \ref{ex_rank4}]
Let $M$ be a simple rank three matroid. Then $M$ is supersolvable if and only if $A_M$  admits a monomial Koszul filtration. This equivalence fails even in rank four.
\end{thm}

The relationships between supersolvability of a simple matroid and various Koszul properties of its Orlik--Solomon algebra are summarized in the following diagram.
\[
\xymatrix@C=2.5pc{
    \substack{\text{supersolvable}}
    \ar@{=>}@/^1pc/[r]^{\text{thm.\ \ref{thm:supersolvable-grobner-flag}}}
    \ar@{=>}@`{c+<1pc,5pc>,p+<-1pc,5pc>}[rrrr]^{
        \text{Shelton, Yuzvinsky \cite{SY97}}
    }    
    &
    \substack{\text{monomial}\\ \text{Gröbner flag}}
    \ar@{=>}@/^1pc/[l]^{\text{thm.\ \ref{thm:grobner-flag-m-chain}}}
    \ar@{=>}@/^1pc/[r]^{\text{def.}}
    &
    \substack{\text{monomial}\\ \text{Koszul filtration}}
    \ar@{.>}@/^1pc/[l]^{\text{exs.\ \ref{ex_rank5} \& \ref{ex_rank4}}}|{\times}
    \ar@{-->}@`{c+<-1pc,-3pc>,p+<1pc,-3pc>}[l]^{\text{rank 3, cor.\ \ref{cor:monomial-koszul-filtration-implies-supersolvable}}}
    \ar@{=>}@/^1pc/[r]^{\text{def.}}
    &
    \substack{\text{Koszul}\\\text{filtration}}
    \ar@{.>}@/^1pc/[l]^{\text{ex.\ \ref{ex_81pt}}}|{\times}
    \ar@{=>}@/^1pc/[r]^{\text{cor.\ \ref{cor:filt-implies-koszul}}}
    &
    \substack{\text{Koszul}}
    \ar@{.>}@`{c+<-1pc,-5pc>,p+<1pc,-5pc>}[llll]^{\text{Le, Lowen, McCullough \cite{LLM26}}}
        |{\times}
    \ar@{.>}@/^1pc/[l]^{\text{ex.\ \ref{ex:koszul-no-KF}}}|{\times}
}
\]

A parallel story arises when considering Koszulness through the existence of quadratic Gröbner bases, where our Example \ref{ex_rank5} also contributes. Although supersolvability of $M$ is equivalent to the existence of a quadratic Gröbner basis in the natural coordinates for $A_M$ \cite{BZ91,Pee03}, it was recently shown in \cite[Corollary 6.5 and Example 6.7]{LLM26} that the more general property of $A_M$ being G-quadratic (where one allows a linear change of coordinates before computing a Gröbner basis) need not imply supersolvability of $M$. This is another manifestation of how working in the natural coordinates is important in order to maintain the combinatorial structure of $M$. Our Example \ref{ex_rank5} shows that even the stronger property of having a (non-monomial!) Gröbner flag need not imply supersolvability.

Along the way, we develop new tools for constructing and identifying Koszul filtrations. For instance, Proposition \ref{pro:Ckf} provides a new criterion for constructing a Koszul filtration in any (not necessarily commutative) standard graded $\K$-algebra. In the context of Orlik--Solomon algebras, we also prove the following purely algebraic result:
\begin{thm}[Theorem \ref{thm:reducedKF}]
An Orlik--Solomon algebra has a Koszul filtration if and only if its reduced Orlik--Solomon algebra does.
\end{thm}
\noindent 
For the definition of \emph{reduced} Orlik--Solomon algebra, see Section \ref{sec_OSalg}. Both Proposition \ref{pro:Ckf} and Theorem \ref{thm:reducedKF} play a crucial role in the construction of our Examples \ref{ex:koszul-no-KF} and \ref{ex_81pt}.

The paper is organized as follows. We start in Section \ref{sec_matroidbackground} with some background on matroids and supersolvability. In Section \ref{sec_koszulfiltrations}, we develop the notion of Koszul filtrations in a non-commutative setting, and establish our existence criterion (Proposition \ref{pro:Ckf}) needed for our examples. Orlik--Solomon algebras are introduced in Section \ref{sec_OSalg}, where we also prove Theorem \ref{thm:reducedKF} for identifying their Koszul filtrations. Section \ref{sec_OSmonKF} contains the main theorems relating supersolvability and the existence of monomial Koszul filtrations. Finally, Sections \ref{sec_rank4and5} and \ref{sec_81pt} are devoted to the examples referred to in the diagram above.

\section{Background on matroids and supersolvability}\label{sec_matroidbackground}
\noindent
We start by establishing some background on matroids needed for the purposes of this paper. Additional background can be found in Oxley's book \cite{Oxley2011}.
\begin{defn}\label{def:rank_function}
A \emph{matroid} is an ordered pair $M=(E,\rho)$ consisting of a finite set $E$, called the \emph{ground set}, together with a \emph{rank function}
$
\rho\colon 2^{E}\to\Z
$
satisfying the following conditions for all subsets
$X,Y\subseteq E$:
\begin{enumerate}
\item[\tagRone] $0\leq\rho(X)\leq |X|$,
\item[\tagRtwo] if $X\subseteq Y$, then $\rho(X)\leq\rho(Y)$, and
\item[\tagRthree] $\rho(X \cap Y)+\rho(X \cup Y)\leq\rho(X)+\rho(Y)$.
\end{enumerate}
\end{defn}
\noindent 
This is equivalent to the definition in \cite{Oxley2011} per \cite[Lemma 1.3.1 and Theorem 1.3.2]{Oxley2011}. There are many other equivalent ways to define matroids; see \cite[Chapter 1]{Oxley2011}.

\begin{num}[Independent and dependent sets, circuits, and flats]
Let $M=(E,\rho)$ be a matroid. The \emph{rank} of $M$ is $\rho(E)$. Let $X\subseteq E$ be any subset.  The set $X$ is \emph{independent} if $\rho(X)=|X|$, and \emph{dependent} otherwise.  
It is a \emph{circuit} if $\rho(X)=|X|-1$ and $\rho(X \setminus \{x\})=|X|-1$ for every $x\in X$. 
A circuit is an inclusion-minimal dependent set. Finally, $X$ is a \emph{flat} if $\rho(X\cup\{e\})>\rho(X)$ for every $e\in E \setminus X$.
We denote the sets of all flats of $M$ by $\flats$. 

Closely related to flats is the \emph{closure operator} $\cl\colon 2^E\to 2^E$, defined by
\[
\cl(X)=\{e\in E \mid \rho(X\cup\{e\})=\rho(X)\}\;,\quad \text{for $X\subseteq E$.}
\]
In particular, $\cl(\cl(X))=\cl(X)$, and $X$ is a flat if and only if $\cl(X)=X$.      
In fact, $\cl(X)$ is the smallest flat containing $X$, and one has that $\flats=\{\cl(X)\mid X\subseteq E\}$. Moreover, for any set $X$ one has $\rho(X)=\rho(\cl(X))$.

The independent sets of a matroid satisfy the augmentation property, which states that if $I$ and $J$ are independent sets with $|I|<|J|$, then there exists $e\in J\setminus I$ such that $I\cup\{e\}$ is independent. Consequently, every independent set $I\subseteq F$, where $F$ is a flat, can be extended to an independent set $J$ with $\cl(J)=F$.
\end{num}

\begin{num}[Lattices]
The set $\flats$ of flats of a matroid forms a lattice under inclusion, providing an important connection between matroid theory and lattice theory. Recall that a \emph{lattice} is a partially ordered set $(L,\preceq)$ in which every pair of elements $x,y\in L$ has a greatest lower bound $x\wedge y$ (their \emph{meet}) and a least upper bound $x\vee y$ (their \emph{join}). We only consider finite lattices. As we will work closely with the lattice of flats, we now recall some background on lattices; for additional details see Roman \cite{Roman2008-qb}.

Let $(\lattice,\preceq)$ be a (finite) lattice with least element $\lbot$, and greatest element $\ltop$. An element $a\in\lattice$ is an \emph{atom} if $a\neq\lbot$ and every $x\in\lattice$ satisfying $x\preceq a$ is either $\lbot$ or $a$. The lattice $\lattice$ is \emph{atomistic} if every element is a join of atoms. The lattice $\lattice$ is \emph{graded} if all maximal chains from $\lbot$ to $\ltop$ have the same length. Equivalently, for every $x,y\in\lattice$ with $x\preceq y$, all maximal chains from $x$ to $y$ have the same length. If $\lattice$ is graded, the \emph{height} of an element $a\in\lattice$, denoted by $\height(a)$, is the length of a maximal chain from $\lbot$ to $a$.
A graded lattice $\lattice$ is \emph{(upper) semimodular} if
\begin{align}\label{semimodular}
\height(x\wedge y)+\height(x\vee y)
\leq \height(x)+\height(y)
\end{align}
for all $x,y\in\lattice$. Finally, a lattice is \emph{geometric} if it is atomistic and semimodular. These are precisely the lattices relevant to matroids: indeed, the poset $(\flats,\subseteq)$ is a geometric lattice \cite[Theorem 1.7.5]{Oxley2011}. In particular, for $F,G\in\flats$,
$$F\wedge G=F\cap G \;,\quad F\vee G=\cl(F\cup G) \;,\quad \lbot=\cl(\varnothing) \;,\quad \text{and}\quad \ltop=E\;.$$
\end{num}

The rank function and the collection of flats of a matroid determine each other uniquely. Indeed, for every $X\subseteq E$, we have $\rho(X)=\height(\cl(X))$. Consequently, flats provide an equivalent axiomatization of matroids.

Loops and parallel elements can, in many contexts, be viewed as redundant elements of a matroid. This leads naturally to the notions of simple matroids and simplification. For a matroid $M=(E,\rho)$, an element $e\in E$ is a \emph{loop} if $\rho(\{e\})=0$, and two distinct elements $e,f\in E$ are \emph{parallel} if $\rho(\{e\})=\rho(\{f\})=\rho(\{e,f\})=1$. A matroid is \emph{simple} if it has no loops or parallel elements. The \emph{simplification} of $M$, denoted by $\simp(M)$, is the matroid obtained by deleting all loops and all but one element from each parallel class.

\begin{num}[Supersolvability]
We end this background section by discussing the supersolvability property of a matroid, which initially arose from Stanley's supersolvable lattices \cite{Sta72}. 
A flat $F$ in a matroid $M=(E,\rho)$ is called \emph{modular} if equality holds in \eqref{semimodular} for $F$ together with any flat $G\in\flats$. That is 
\begin{align*}
&\rho(F\wedge G)+\rho(F\vee G)=\rho(F)+\rho(G), \quad \text{or equivalently,}\\
&\rho(F\cap G)+\rho(F\cup G)=\rho(F)+\rho(G)\;.
\end{align*}
In fact, by \cite[Proposition 6.9.2]{Oxley2011}, when $M$ has no loops, it is enough to check modularity against disjoint flats: A flat $F$ is modular if and only if every $G\in \flats$ with $F\cap G=\varnothing$ satisfies $\rho(F\cup G)=\rho(F)+\rho(G)$.

A matroid $M=(E,\rho)$ of rank $r$ is called \emph{supersolvable} if its lattice of flats admits a maximal chain
\[
\cl(\varnothing)=F_0\subset F_1\subset\cdots\subset F_r=E
\]
in which each $F_i$ is a modular flat of rank $i$. Such a chain is called an \emph{$M$-chain}.
\end{num}

\section{Koszul filtrations for standard graded $\K$-algebras}\label{sec_koszulfiltrations}
\noindent
One of the goals of this paper is to better understand the supersolvable property of matroids via the existence of Koszul filtrations for their associated Orlik--Solomon algebras. Needed for this is the notion of Koszul filtrations in the non-commutative setting, which we develop here. 

We start by recalling the definition of a Koszul algebra. For a field $\K$, let $\K\langle x_1, \ldots, x_n \rangle$ denote the free associative algebra on variables $x_1, \ldots, x_n$.
We consider an algebra $R=\K\langle x_1, \ldots, x_n \rangle/P$ where $P$ is a two-sided homogeneous ideal. We may consider $R=\bigoplus_{i \geq 0} R_i$ as a standard graded $\K$-algebra, and let $\m$ denote the (two-sided) homogeneous maximal ideal of $R$, i.\,e.\ $\m=\bigoplus_{i \geq 1}R_i$. Consider a minimal free resolution 
\[\label{eq:resolution}
\xymatrix{
\cdots \ar[r] & R^{\beta_i} \ar[r]^{\varphi_i} & R^{\beta_{i-1}} \ar[r]^{\varphi_{i-1}} & \cdots \ar[r]&  R^{\beta_1} \ar[r]^{\varphi_1} & R \ar[r] & \K \ar[r] & 0
}\]
of $\K \cong R/\m$ as an $R$-module. Note that this sequence may be infinite. 
 The resolution is graded, in the sense that each free module can be decomposed as 
\[R^{\beta_i} = \bigoplus_{j \geq 0} R(-j)^{\beta_{i,j}}
\]
where $R(-j)$ means a shift in the grading by $-j$, i.\,e.\ $R(-j)_k=R_{k-j}$. The maps $\varphi_i$ can be represented as matrices where the entries are homogeneous elements of $R$.  The shifts are chosen so that the maps $\varphi_i$ are degree preserving. Since the resolution is minimal, all non-zero matrix entries have positive degree.  
If all the entries, for all $\varphi_i$, belong to $R_1$ the algebra $R$ is \emph{Koszul}. In other words, $R$ is Koszul if $\beta_{i,j}=0$ when $i\ne j$; or alternatively, if $\tor_i^R(\K,\K)_j=0$ if $i \ne j$.

Koszul filtrations were first introduced in \cite{CTV2001}, and have so far primarily been considered in the commutative setting. In Definition \ref{def:koszul_filtration} we generalize the idea to graded algebras defined by two-sided ideals as above. 

Note that the graded maximal ideal $\m$ is generated by the variables $x_1, \ldots, x_n$, both considered as a two-sided and as a one-sided ideal. All two-sided and one-sided ideals in this paper are implicitly assumed to be homogeneous.
For a right ideal $I$ and an element $x \in R$ we define the (right) colon ideal $I:x=\{ r \in R \ | \ xr \in I\}$ w.\,r.\,t.\ right multiplication, so that $I:x$ is a right ideal. 

\begin{defn}\label{def:koszul_filtration}
Let $R$ be a standard graded $\K$-algebra. A \emph{Koszul filtration} of $R$ is a family $\cF$ of right ideals of $R$ such that
\begin{enumerate}
\item[\tagKFlin] every ideal in $\cF$ is generated by linear forms,
\item[\tagKFmax] the graded maximal ideal $\mathfrak{m}$ belongs to $\cF$, and
\item[\tagKFcol] for each nonzero $I \in \cF$ there exists a $J \in \cF$ such that
\begin{itemize}
\item $I=J+\ell R$ for some $\ell \in R_1$ such that $\ell  \notin J$, and
\item $J:\ell  \in \cF.$
\end{itemize}
\end{enumerate}
\end{defn}

The proof of Theorem \ref{thm:filtration} below is essentially identical to the proof in the commutative case as presented in \cite{CTV2001} and \cite{CDNR2012}. A non-commutative version was considered in \cite[Proposition 2.2]{Pio05}; the proof here is closer to the commutative version and is included for completeness.

\begin{thm}\label{thm:filtration}
Let $R$ be a standard graded $\K$-algebra. If $R$ has a Koszul filtration $\cF$ then $\tor_i^R(R/I,\K)_j=0$ when $i\ne j$ and $I \in \cF$. 
\end{thm}
\begin{proof}
The proof is by double induction over $i$ and the number of generators of $I$. For the base case $i=0$ we compute
\[
\tor^R_0(R/I, \K) = R/I \otimes_R R/\m = R/\m
\]
and $[R/\m]_j=0$ if $j \ne 0$. If $I=0$ we compute $\tor_i(R,\K)$ which is $0$ for $i>0$ since $R$ is a free $R$-module. We proceed with the induction. Suppose $I \in \cF$ is not the zero ideal. Then there exists a $J \in \cF$ such that $I=J+\ell R$ for some linear form $\ell$ and $J:\ell  \in \cF$. 
Consider the exact sequence 
\[\xymatrix{
0 \ar[r] & \frac{R}{J:\ell }(-1) \ar[r]^-{\ell \cdot}  & \frac{R}{J} \ar[r] & \frac{R}{I} \ar[r] & 0
}
\]  
where the map $\frac{R}{J:\ell}(-1) \xrightarrow{\  \ell \cdot \ } \frac{R}{J}$ is given by left multiplication by $\ell$. 
Applying $\tor^R(-,\K)$ gives a long exact sequence
\[
\begin{aligned}
\cdots \to  & \tor_i^R(\tfrac{R}{J:\ell}(-1),\K) \to \tor_i^R(\tfrac{R}{J},\K) \to \tor_i^R(\tfrac{R}{I},\K) \to \\
& \to  \tor_{i-1}^R(\tfrac{R}{J:\ell}(-1),\K) \to  \tor_{i-1}^R(\tfrac{R}{J},\K) \to \tor_{i-1}^R(\tfrac{R}{I},\K) \to \\
& \quad  \cdots \to \tor_0^R(\tfrac{R}{J:\ell}(-1),\K) \to \tor_0^R(\tfrac{R}{J},\K) \to \tor_0^R(\tfrac{R}{I},\K) \to 0.
\end{aligned}
\]
We are interested in the pieces 
\[
\tor_i^R(\tfrac{R}{J},\K)_j \to \tor_i^R(\tfrac{R}{I},\K)_j \to  \tor_{i-1}^R(\tfrac{R}{J:\ell},\K)_{j-1}
\]
for each $i$ and each $j \ne i$. By induction on the number of generators of the ideals we have $\tor_i^R(\tfrac{R}{J},\K)_j=0$. By induction over $i$ we have  $\tor_{i-1}^R(\tfrac{R}{J:\ell},\K)_{j-1}=0$. Then $ \tor_i^R(\tfrac{R}{I},\K)_j=0$.
\end{proof}

\begin{cor}\label{cor:filt-implies-koszul}
If $R$ has a Koszul filtration then $R$ is Koszul.
\end{cor}
\begin{proof}
Take $I=\m$ in Theorem \ref{thm:filtration}.
\end{proof}

Recall that the regularity of an $R$-module $M$ is defined as
\[
\reg_R(M) = \sup\{j-i \ | \ \tor_{i}^R(M,\K)_j\ne 0\}.
\]
The next result is known in the commutative setting, see \cite[Theorem 3.2]{CDNR2012}. The same proof applies in our setting, but we include it for completeness. 
\begin{thm}\label{thm:quotient}
Let $R$ be a standard graded $\K$-algebra and $I$ a two-sided ideal of $R$. If $R$ is Koszul and $\reg_R(R/I)\leq 1$, then the $\K$-algebra $R/I$ is Koszul.
\end{thm}
\begin{proof}
Let $F\xrightarrow{\sim} \K$ be the minimal free resolution of $\K$ over $R/I$. Let $M_i$ be the $i$-th syzygy of $\K$ in $F$. We argue by induction on $i\geq 0$ that $\reg_R(M_i)\leq i$ and $M_i$ is generated in degree $i$. The case $i=0$ is clear: $\K$ is generated in degree $0$, and $\reg_R(\K)=0$ since $R$ is Koszul. Now suppose that $\reg_R(M_{i})\leq i$ and $M_{i}$ is generated in degree $i$. The exact sequence 
\[
\xymatrix{
0 \ar[r] & M_{i+1} \ar[r] & F_i \ar[r] & M_{i} \ar[r] & 0
}
\]
implies that $\reg_R(M_{i+1})\leq \max\{\reg_R(F_i),\reg_R(M_i)+1\}$. This follows by looking at the long exact sequence obtained by applying $\tor^R(-,\K)$. Since $M_i$ is generated in degree $i$, one has that $F_i\cong R/I(-i)^{\beta_{i,i}}$. Thus $\reg_R(F_i)=\reg_R(R/I)+i\leq i+1$. It follows that $\reg_R(M_{i+1})\leq i+1$. Minimality of $F$ implies that $M_{i+1}$ has generators in degree at least $i+1$. Moreover, by definition $\sup\{b-a \mid \tor^R_a(M_{i+1},\K)_b\not=0\}=\reg_R(M_{i+1})\leq i+1$ implies in particular that
$$\tor^R_0(M_{i+1},\K)_j=(M_{i+1}\otimes_R \K)_j\cong (M_{i+1}\otimes_{R/I}\K)_j =0\quad \text{for all $j>i+1$}$$
that is, there are no generators in degree larger than $i+1$. Thus, as $M_i$ is generated in degree $i$ for each $i\geq 0$, it follows that the resolution $F$ is linear over $R/I$ and so $R/I$ is Koszul.
\end{proof}

\begin{cor}
If $R$ has a Koszul filtration $\cF$ and $I\in \cF$ is a two-sided ideal, then the $\K$-algebra $R/I$ is Koszul.
\end{cor}
\begin{proof}
Theorem \ref{thm:filtration} implies that $\beta_{i,j}^R(R/I)=0$ when $i \ne j$, and hence $\reg_R(R/I)=0$. Now one applies Theorem \ref{thm:quotient} to get that $R/I$ is Koszul.
\end{proof}

We end this section by giving a condition for checking that an algebra has a Koszul filtration. This can be seen as a generalization of \cite[Lemma 2.7]{CRV2001} which considers the case
when $R$ is commutative and $|C|=1$.
\begin{pro}\label{pro:Ckf}
Let $R$ be a standard graded $\K$-algebra. If there is a set $C\subseteq R_1$ such that
$C^2=0$, and $CR_1=R_2$
then $R$ has a Koszul filtration given by:
$$\cF=\{UR\ | \ U\subseteq C\} \cup \{WR \ | \ C\subseteq W \subseteq R_1\}. $$
\end{pro}

\begin{proof}
The set $\mathcal{F}$ consists of right ideals generated by elements in $R_1$, and the maximal ideal $\m$ is a member of $\mathcal{F}$.

Notice that any proper right ideal containing $C$ is linearly generated, as $C$ generates all of $R_2$.

Consider a nonzero ideal $UR$ with $U\subseteq C$, where $U$ is a minimal generating set of $UR$. Let $U'=U\setminus \{\ell\}$ for some $\ell\in U$. We shall prove that $U'R:\ell$ belongs to $\cF$, which follows if $C\subseteq (U'R:\ell)$. For this, note that for any $c\in C$ we have $\ell c=0$ as $\ell\in C$ and $C^2=0$.

Now take an ideal $WR$ with $C\subseteq W \subseteq R_1$ and $CR\subsetneq WR$, where $W$ is minimal among subsets of $R_1$ containing $C$ and generating $WR$. Let $W'=W\setminus \{\ell\}$ for some $\ell \in W \setminus C$. Again, we want to prove that the colon ideal $W'R:\ell$ contains $C$. Since $\ell c\in R_2$ and $R_2=CR_1\subseteq W'R$ we have that $\ell c\in W'R$ and hence $C\subseteq (W'R:\ell)$.

We have now proved that $\mathcal{F}$ satisfies all criteria for a Koszul filtration.
\end{proof}

\begin{rem}
The algebra $R$ in Proposition \ref{pro:Ckf} has graded components $R_i=0$ for $i\geq 3$. This follows from the properties of the set $C$ and the fact that $R$ is generated in degree 1 since, for $i \geq 3$
    \[
    R_i= R_2R_{i-2}=CR_1R_{i-2}=CR_2R_{i-3}=C^2R_1R_{i-3}=0.
    \]
\end{rem}

\section{Orlik--Solomon algebras}\label{sec_OSalg}
\noindent
Let $M=(E,\rho)$ be a matroid with $|E|=n$. 
Let $V$ be an $n$-dimensional vector space over a field $\K$ with basis $\{x_i\}_{i\in E}$.  Recall that the \emph{exterior algebra} is the standard graded $\K$-algebra $\Lambda=\bigwedge_{\K}V$ generated by $\{x_i\}_{i\in E}$ (in degree one), subject to the relations
\[
x_i^2=0
\quad\text{and}\quad
x_ix_j=-x_j x_i
\quad\text{for $i\ne j$ in $E$}.
\]
That is, $\Lambda$ is isomorphic to the quotient of the free associative algebra $\K\langle x_1,\ldots,x_n\rangle$ by the two-sided ideal  
$(x_1^2,\ldots,x_n^2,\{x_ix_j+x_jx_i\}_{1\leq i< j\leq n})$.

Fix any total order $\prec$ on $E$.
For a subset $S=\{i_1,\ldots,i_m\}\subseteq E$ with $i_1\prec \cdots \prec i_m$, define $x_S=x_{i_1}\cdots x_{i_m}$ and
$x_\varnothing=1$. The set $\{x_S\}_{S\subseteq E}$ forms a $\K$-basis of the exterior algebra $\Lambda$, with graded components
$\Lambda^d=\operatorname{span}_{\K}\{x_S\mid S\subseteq E,\ |S|=d\}$.

The \emph{boundary operator} on $\Lambda$ is the graded $\K$-linear map $\partial:\Lambda\to \Lambda$ of degree $-1$ defined by
\[
\partial(x_S)=\sum_{t=1}^m(-1)^{t-1}x_{\widehat S_t},
\]
where $S=\{i_1,\ldots,i_m\}\subseteq E$ with $i_1\prec\cdots\prec i_m$, and $\widehat S_t=S\setminus\{i_t\}$. In particular $\partial(x_i)=1$ for all $i\in E$, and $\partial(x_\varnothing)=0$.
The boundary operator satisfies $\partial^2=0$ and also the Leibniz rule, that is, 
$\partial(fg)=\partial(f)g+(-1)^{\deg(f)}f\partial(g)$ for homogeneous $f,g\in \Lambda$.

As $\Lambda$ is a graded-commutative algebra, right and left homogeneous ideals coincide. The same holds for any quotient of $\Lambda$ by a homogeneous ideal. As all ideals considered here will be homogeneous we simply write \emph{ideal} in the sequel. 

\begin{defn}\label{OS}
The \emph{Orlik--Solomon ideal} of a matroid $M$ is the ideal 
\[
I_M=\big(\partial(x_C)\mid C\subseteq E \text{ is a circuit}\big)\subseteq \Lambda
\]
and the \emph{Orlik--Solomon algebra} of $M$ is the quotient algebra \[
A_M=\Lambda/I_M\;.
\]
We use the same notation $x_i$ for the generators of $\Lambda$ and their images in $A_M$. When $M$ is understood, we just write $I$ and $A$ in place of $I_M$ and $A_M$.
\end{defn}

The Orlik--Solomon algebra does not depend on the choice of total order $\prec$ on $E$, since a different choice at most changes the sign of $\partial(x_C)$ for circuits $C$, and thus the defining ideal $I$ remains the same.

Since $I$ is homogeneous, the Orlik--Solomon algebra $A$ inherits the natural grading from the exterior algebra, $A=\bigoplus_{d\geq 0}A_d$, where $A_d$ is the degree $d$ component of $A$.
For any circuit set $C\subseteq E$, one has $\partial(x_C)\in I$, and thus $x_C=\pm x_{c}\partial(x_C)\in I$ for any $c \in C$. It follows that for any dependent set $S\subseteq E$ one has $x_S=0$ in $A$.
Since every subset $S\subseteq E$ with $|S|>\rho(E)$ is dependent, we have $A_d=0$ for all $d>\rho(E)$.

\begin{num}\label{boundary}
The map $\partial$ induces a boundary operator on $A$. Indeed, since $\partial^2=0$ and $\partial$ satisfies the Leibniz rule, we have $\partial(I)\subseteq I$. Consequently, $\partial$ induces a graded $\K$-linear map $\partial:A\to A$ of degree $-1$ also satisfying the Leibniz rule. 
\end{num}

\begin{num}\label{Mgrading}
Let $\flats$ be the lattice of flats of $M$. Another grading of $A$ is the \emph{$M$-grading}:
\begin{equation*}
A=\bigoplus_{F\in\flats}A_F\;,
\end{equation*}
where $A_F=\spn\{x_S\mid S\subseteq E\text{ independent},\ \cl(S)=F\}$ for each flat $F$. 

This grading satisfies $A_FA_{G}\subseteq A_{\cl(F \cup G)}$ for all $F,G\in\flats$. Indeed, if $x_U\in A_F$ and $x_V\in A_{G}$, then $x_Ux_V$ is either $0$ (if $U\cap V\not=\varnothing$) or $\pm x_{U\cup V}$ (if $U\cap V=\varnothing$). Since $\cl(U\cup V)=\cl(F\cup G)$, it follows that $x_Ux_V\in A_{\cl(F\cup G)}$, and  $A_FA_{G}\subseteq A_{\cl(F\cup G)}$.

Moreover, if $M$ has no loops, each $A_F$ is nonzero. Indeed, every flat is the closure of an independent set $S$, and $x_S\not=0$ in $A$, for example by \cite[Lemma 7.10.1(i)]{Bjö92}.

The $M$-grading refines the natural grading, and one has for each $d\geq 0$ (see e.g., \cite[Section 1.3]{FK22}) that
\begin{equation*}
A_d=\bigoplus_{\substack{F\in\flats\\ \rho(F)=d}}A_F\;.
\end{equation*}
\end{num}

\begin{num}
If $M$ contains a loop, then $A=0$. If $i$ and $j$ are parallel elements of $E$, then $x_i=x_j$ in $A$. Thus if $M$ has no loops, then $A_M\cong A_{\simp(M)}$.
Consequently, for the purpose of studying the Orlik--Solomon algebra $A$, we may assume that $M$ is simple.

Moreover, the lattice of flats of $M$ is isomorphic to the lattice of flats of the simplification of $M$.
\end{num}

Another useful decomposition of the graded components $A_d$ can be obtained by considering the kernel of the boundary operator; see \ref{boundary}. Let $\bbar{A} = \ker(\partial: A \to A)$. Notice that $\bbar{A}$ is a subalgebra of $A$ as it is closed under multiplication and $1 \in \bbar{A}$. Following \cite{LLM26}, we call this the \emph{reduced Orlik--Solomon algebra} of $M$.
Note that $\bbar{A}$ also may be viewed as the subalgebra of $A$ generated by the differences $x_i-x_j$ for all $i, j \in E$, and thus inherits the grading from $A$.

\begin{pro}\label{pro:ker_decomp}
Let $A$ be the Orlik–Solomon algebra of a matroid $M$.
For any $u \in A_1$ such that $\partial(u)=1$ we have
\[
A_d= u\bbar{A}_{d-1} \oplus \bbar{A}_d\;.
\]
\end{pro}
\begin{proof}
Take any $a \in A_d$ and write $a=u\partial(a)+(a-u\partial(a))$. Then $u\partial(a) \in u\bbar{A}_{d-1}$, and since 
\[
\partial(a-u\partial(a)) = \partial(a) -\partial(u)\partial(a)=0
\]
we have $a-u\partial(a) \in \bbar{A}_{d}$. This proves $A_d= u\bbar{A}_{d-1} + \bbar{A}_d$. To see that the sum is direct, take a nonzero $a \in \bbar{A}_{d-1}$ and notice that 
\[
\partial(ua)=\partial(u)a-u\partial(a)=a \ne 0.
\]
Hence $u\bbar{A}_{d-1} \cap \bbar{A}_d= 0$ which completes the proof. 
\end{proof}

\begin{pro}\label{pro:ker_subalg}
Let $A$ be the Orlik--Solomon algebra of a matroid $M$. Then $\bbar{A}_d=0$ for $d \geq \rho(M)$. 
\end{pro}

\begin{proof}
We have $A_d=0$ for $d\geq \rho(M)+1$. By Proposition \ref{pro:ker_decomp} $A_d=u \bbar{A}_{d-1} \oplus \bbar{A}_d$ for any $u \in A_1$ such that $\partial(u)=1$. Then $u\bbar{A}_{d}=0$ for $d \geq \rho(M)$. Let $a \in \bbar{A}_d$ for some $d \geq \rho(M)$. Since $ua=0$ we have 
\[
0=\partial(ua)=\partial(u)a-u\partial(a)=a,
\]
so $\bbar{A}_d=0$ for $d\geq \rho(M)$. 
\end{proof}

It follows from the decomposition $A=\bbar{A}\oplus u\bbar{A}$ (provided from Proposition \ref{pro:ker_decomp}) that $A\cong \bbar{A}\otimes_\K \bigwedge_{\K}\K u$. As noted in \cite[Proposition 2.15]{LLM26}, $\bbar A$ is Koszul if and only if $A$ is Koszul. This follows from the fact that $\bigwedge_{\K}\K u$ is Koszul, and that two algebras are Koszul if and only if their tensor product is Koszul  per \cite[Theorem 4(c)]{BF1985}. We end this section by showing a more refined result: Koszul filtrations of a reduced Orlik--Solomon algebra can be extended to the original Orlik--Solomon algebra, and conversely they descend to the reduced algebra.

\begin{thm}\label{thm:reducedKF}
An Orlik--Solomon algebra $A$ has a Koszul filtration if and only if the reduced Orlik--Solomon algebra $\bbar{A}$ does.
\end{thm}

\begin{proof}
Assume first that $\bbar{A}$ has a Koszul filtration.
By Proposition \ref{pro:ker_decomp} we have $A=\bbar{A} \oplus u\bbar{A}$ for some $u\in A_1$ with $\partial(u)=1$.

Let $\bbar{\cF}$ be a Koszul filtration of $\bbar{A}$. We shall prove that the set of all ideals $IA$ and $IA+uA$ where $I \in \bbar{\cF}$ is a Koszul filtration for $A$. 

Let $I \in \bbar{\cF}$ be nonzero. Then $I=(\ell_1, \ldots, \ell_s)$ for some $\ell_1, \ldots, \ell_s \in \bbar{A}_1$, such that $J=(\ell_1, \ldots, \ell_{s-1})$ and $J:_{\bbar{A}} \ell_s$ are also members of $\bbar{\cF}$. 

We will prove that  $JA:_A\ell_s=(J:_{\bbar{A}} \ell_s)A$. 
Let $g\in A$ such that $\ell_sg\in JA$. We have $\ell_sg=\ell_1h_1 + \dots + \ell_{s-1}h_{s-1}$ for some $h_1, \ldots, h_{s-1}\in A$. Since $\partial(\ell_i)=0$ we have
\[\partial(\ell_sg)=-(\ell_1\partial(h_1) + \dots +\ell_{s-1}\partial(h_{s-1}))\;.\] 
By Proposition \ref{pro:ker_decomp} we have $g=g_1+ug_2$ where $g_1, g_2 \in \bbar{A}$.  Then
\[    
\partial(\ell_sg)=\partial(\ell_sg_1+\ell_s ug_2)=\partial(\ell_sg_1) -\ell_s\partial(u)g_2+\ell_su\partial(g_2)=-\ell_s g_2
\]
and hence $\ell_s g_2=\ell_1\partial(h_1) + \dots + \ell_{s-1}\partial(h_{s-1}) \in J$. Since we have $\ell_s ug_2=(-1)^{|g_2|}\ell_sg_2u\in JA$, we obtain $\ell_sg_1=\ell_sg-\ell_sug_2\in JA\cap \bbar{A}=(J\oplus Ju)\cap \bbar{A}=J$. Thus $g_1,g_2\in J:_{\bbar{A}}\ell_s$, so that $g=g_1+ug_2\in (J:_{\overline{A}}\ell_s)A$. The reverse inclusion follows since $\ell_s(J:_{\bbar{A}}\ell_s)\subseteq J$ implies that $\ell_s(J:_{\bbar{A}}\ell_s)A\subseteq JA$. This shows that $JA:_A\ell_s=(J:_{\bbar{A}}\ell_s)A$.

Next we shall prove that $IA:_Au=IA+uA$. Take $f\in A$ such that $uf \in IA$. We have $IA=(\ell_1, \ldots, \ell_s)A$ so $uf=\ell_1f_1 + \cdots + \ell_sf_s$ for $f_i\in A$. We have 
\[
\partial(uf)=-(\ell_1\partial(f_1) + \cdots + \ell_s\partial(f_s))
\]
and
\[
\partial(uf)=f-u\partial(f)\;.
\]
Hence
\[
f=u\partial(f)-(\ell_1\partial(f_1) + \cdots + \ell_s\partial(f_s)) \in IA+uA.
\]
Conversely, any element of $IA+uA$ belongs to $IA:_Au$ since $u^2=0$. 

We have now proved that the set of ideals $IA$ and $IA+uA$ for which $I \in \bbar\cF$ satisfies the conditions of a Koszul filtration. 

For the converse implication assume that $A$ has a Koszul filtration $\cF$. We shall prove that
\[
\bbar\cF=\{ I \cap \bbar{A} \ | \ I \in \cF  \}
\]
is a Koszul filtration for $\bbar A$. We start by proving that the ideals $\bbar{I}=I \cap \bbar{A}$ for $ I \in \cF$ are linearly generated. If $I$ is already generated by members of $\bbar A$ this is clear. If not, we may suppose $I=(\ell_1, \dots, \ell_s)$ and $\partial(\ell_1) \ne 0.$ After rescaling we may also assume $\partial(\ell_1)=1$. We may also assume that $\partial(\ell_i)=0$ for $i>1$ as $\ell_i$ can otherwise be replaced by $\ell_i-\partial(\ell_i)\ell_1$ without affecting the ideal $I$. Note that if $I=(\ell_1)$, then $\bbar{I}=(0)$.
Now take $f \in \bbar I$. We have $f=\ell_1 h_1 + \dots+ \ell_s h_s$ for some $h_1, \ldots, h_s$, and $\partial(f)=0$. Then 
\[
0=\partial(\ell_1h_1 + \dots + \ell_sh_s)=h_1-\ell_1\partial(h_1)- \dots - \ell_s \partial(h_s)
\]
and we see that $h_1 \in I$. Then $h_1=\ell_1 \partial(h_1) + \dots + \ell_s \partial(h_s)$, and since $\ell_1^2=0$ 
\begin{align*}
f&=-\ell_2\ell_1\partial(h_2) - \dots - \ell_s \ell_1 \partial(h_s) + \ell_2 h_2 + \dots+ \ell_s h_s\\
&=\ell_2(h_2-\ell_1\partial(h_2))+\cdots +\ell_s(h_s-\ell_1\partial(h_s))\in (\ell_2, \dots ,\ell_s)\bbar{A},
\end{align*}
using that $h_i-\ell_1\partial(h_i)\in \bbar{A}$ since $\partial(\ell_1)=1$ and $\partial^2=0$. We can conclude that $\ell_2, \ldots, \ell_s$ is a generating set for $\bbar I$. 

Following the same construction we write $\m=(x_1, x_1-x_2, \dots, x_1-x_n)$ and get $\m \cap \bbar{A}=(x_1-x_2, \dots, x_1-x_n)$, so the maximal ideal of $\bbar A$ belongs to $\bbar \cF$. 

Last, for each $I \in \cF$ we need to check that $\bbar{I}$ satisfies \tagKFcol\ of Definition \ref{def:koszul_filtration}. Since $\cF$ is a Koszul filtration there is a $J \in \cF$ such that $I=J+(\ell)$ and $J:_A\ell \in \cF$. If $\bbar{I}=\bbar{J}$ we proceed the argument with $J$ instead of $I$. Assume  $\bbar{I} \ne \bbar{J}$. If all generators of $I$ are in $\bbar A$ it is clear that $\bbar{I}=\bbar{J}+(\ell')$ for some $\ell' \in \bbar{A}$. If $I$ can not be generated only by linear forms in $\bbar A$ then we saw above that $\bbar{I}$ has one less (minimal) generator than $I$. The same holds for $\bbar{J}$, and since $\bbar{J} \subset \bbar{I}$ we have $\bbar{I}=\bbar{J}+(\ell')$ for some $\ell' \in \bbar{A}$ also in this case. Now $\ell' \in I$ and $\ell' \notin J$ so $I=J+(\ell')$. Note that if $J+(\ell)=J+(\ell')$ then $(J:_A\ell)=(J:_A\ell')$, and hence $(J:_A\ell') \in \cF$. Finally, we claim that
\[
(\bbar{J}:_{\bbar{A}}\ell') \cap \bbar{A} = ({J}:_{A}\ell') \cap \bbar{A} .
\]
The inclusion $\subseteq$ is clear. Take $a \in ({J}:_A\ell') \cap \bbar{A}$. Then $\ell'a \in J$. Since both $a$ and $\ell'$ are in $\bbar{A}$ we in fact have $\ell'a \in \bbar{J}$, which proves the claim. This shows that $(\bbar{J}:_{\bbar{A}}\ell') \in \bbar{\cF}$, and the proof is complete.
\end{proof}

\section{Monomial Koszul filtrations for Orlik--Solomon algebras}\label{sec_OSmonKF} 
\noindent
Given a matroid $M=(E,\rho)$ and a subset $S\subseteq E$ we define the ideal 
$$J_S\colonequals ( x_s \ | \ s\in S) $$
of the Orlik--Solomon algebra $A=A_M$. 
Recall that homogeneous left and right ideals coincide in an Orlik--Solomon algebra, so we do not distinguish between the two. In this section we will study Koszul filtrations consisting of ideals $J_S$.

Recall that for each flat $F\in \flats$ of $M$,
\begin{align*}
A_F&=\spn\{x_U\mid U\subseteq E,\ \cl(U)=F\}\\
&=\spn\{x_U\mid U\subseteq E \text{ independent},\ \cl(U)=F\}\;.
\end{align*}
We start with a description of $J_S$ in terms of flats intersecting $S$.
\begin{lem}\label{lem:JS}
Let $M=(E,\rho)$ be a matroid and $\flats$ its lattice of flats. 
For any $S\subseteq E$
\[
J_S=\bigoplus_{\substack{F\in \flats\\ F\cap S\ne \varnothing}}A_F\;.
\]
\end{lem}
\begin{proof}
The decomposition $A=\bigoplus_{F\in \flats}A_F$ satisfies $A_FA_{F'}\subseteq A_{\cl(F\cup F')}$ for all $F,F'\in \flats$ by the grading described in \ref{Mgrading}. In particular, for any flat $G$ one has $x_sA_G\subseteq A_{\cl(G\cup \{s\})}$, so elements of $x_sA_G$ must belong to $A_F$ for some flat $F$ containing $s$. Consequently, $J_S\subseteq\bigoplus_{\substack{F\in \flats\\ F\cap S\ne \varnothing}}A_F$. 

Conversely, take a flat $F$ such that $F\cap S\ne \varnothing$ and choose $s\in F\cap S$. By the definition of $A_F$, it suffices to show that $x_U\in J_S$ whenever $\cl(U)=F$.  If $s\in U$ it is clear that $x_U \in J_S$. If $s\not\in U$, then $U\cup \{s\}$ is dependent since $s\in \cl(U)$, hence $x_sx_U=0$. Then application of the boundary operator yields
$$0=\partial(x_sx_U)=x_U-x_s\partial(x_U)$$
thus $x_U=x_s\partial(x_U)\in J_S$.
\end{proof}
Consequently, for $d\geq 0$, one has 
\begin{equation}\label{JS-flat-grading}
(J_S)_d=\displaystyle\bigoplus_{\substack{F\in\flats,\ \rho(F)=d\\ F\cap S\neq\varnothing}} A_F,
\end{equation}
since $A_F$ is concentrated in degree $\rho(F)$.

For an element $u\in A$, define the \emph{annihilator ideal} as the colon ideal w.\,r.\,t.\ the zero ideal 
\[\ann(u)=0:u=\{a\in A \mid ua=0\}.\] 
It turns out that for each $t\in E$, the ideal $J_{\{t\}}=(x_t)$ is an annihilator ideal, as we show next, and we will use this to subsequently describe the colon ideals $J_S:x_t$.
\begin{lem}\label{lem:ann-generator}
Let $M=(E,\rho)$ be a matroid.
For every $t\in E$,
\[
\ann(x_t)=(x_t)\;.
\]
\end{lem}
\begin{proof}
For $x_ta\in (x_t)$, one has $x_t(x_ta)=x_t^2a=0$, hence  $\ann(x_t)\supseteq (x_t)$.
Conversely, let $a\in \ann(x_t)$, so that $x_ta=0$. It follows that $0=\partial(x_ta)=a-x_t\partial(a)$ and so $a=x_t\partial(a)\in (x_t)$.
\end{proof}

\begin{pro}\label{pro:JS-colon-generator}
Let $M=(E,\rho)$ be a matroid and $\flats$ its lattice of flats. 
For every $S\subseteq E$ and $t\in E$,
\[
J_S : x_t =\displaystyle\bigoplus_{\substack{F\in\flats \\ t \in F \text{ or } \cl(F \cup \{t\}) \cap S \neq \varnothing}} \hspace{-10pt}A_F.
\]
\end{pro}
\begin{proof}
Let $\cG=\{F\in\flats \mid t\in F \text{ or } \cl(F\cup \{t\})\cap S\not=\varnothing\}$.
First, we show $J_S:x_t \supseteq \bigoplus_{F \in \cG}A_F$. Combining Lemmas \ref{lem:JS} and \ref{lem:ann-generator} gives $\ann(x_t)=\bigoplus_{F\in\flats,\ t\in F}A_F$, and hence $x_tA_F=0$ whenever $t\in F$. If $\cl(F\cup \{t\})\cap S\not=\varnothing$, then $x_tA_F\subseteq A_{\cl(F\cup \{t\})}\subseteq J_S$ by Lemma \ref{lem:JS}. Thus $J_S:x_t \supseteq \bigoplus_{F \in \cG}A_F$ holds. 

For the other inclusion, let $a\in J_S: x_t$. Write $a=a'+a''$ where $a'\in \bigoplus_{F\in \cG}A_F$ and $a''\in \bigoplus_{F\not\in \cG}A_F$. 
First note that $x_ta'\in J_S$ by the previously proved containment. As $x_ta,x_ta'\in J_S$, we get $x_ta''\in J_S$ as well. On the other hand, for $F\not\in \cG$, we have $\cl(F\cup \{t\})\cap S=\varnothing$, and so 
\[x_ta''\in \sum_{F\not\in \cG}A_{\cl(F\cup \{t\})}\subseteq \bigoplus_{\substack{F'\in \flats \\ F'\cap S=\varnothing}}A_{F'}.\]
By the description of $J_S$ in Lemma \ref{lem:JS} the only possibility is $x_ta''=0$. Thus $a''\in \ann(x_t)=\bigoplus_{t\in F}A_F \subseteq \bigoplus_{F \in \cG}A_F$, and hence $a=a'+a''\in \bigoplus_{F\in \cG}A_F$, as desired.
\end{proof}
Consequently, for $d\geq 0$, one has 
\begin{equation}\label{JS-colon-generator-degrees}
(J_S:x_t)_d=\displaystyle\bigoplus_{\substack{F\in\flats,\ \rho(F)=d \\ t \in F \text{ or } \cl(F \cup \{t\}) \cap S \neq \varnothing}} A_F.
\end{equation}

\begin{defn}
Let $M=(E,\rho)$ be a matroid.
For $S\subseteq E$ and $t\in E\setminus S$, define the \emph{$S$-star of $t$} to be
\[
\Star{S}{t}=\bigcup_{s\in S\cup\{t\}}\cl(\{s,t\}).
\]
\end{defn}
If $M$ is simple, then
\[
\Star{S}{t}=
\begin{cases}
\{t\} & \text{if } S=\varnothing\\
\displaystyle \bigcup_{\substack{F\in\flats, \ \rho(F)=2, \\ t\in F,\ F\cap S\neq\varnothing}} \hspace{-12pt}F
& \text{if } S\neq\varnothing
\end{cases}
\]

\begin{thm} \label{thm:linear-monomial-colon-ideal}
Let $M=(E,\rho)$ be a simple matroid, $\flats$ be its lattice of flats, and let $S\subseteq E$ and $t\in E\setminus S$. The ideal $J_S:x_t$ is generated in degree one if and only if the pair $(S,t)$ satisfies
\begin{equation}\label{eq:rank-two-detecting}
F\cap \Star{S}{t}=\varnothing \ \implies\ \cl(F\cup\{t\})\cap S=\varnothing \quad \text{ for every }F\in\flats.
\end{equation}
Moreover, if this condition holds, then 
$$J_S:x_t=J_{\Star{S}{t}}\;.$$
\end{thm}

\begin{proof}
As $M$ is simple, the rank-one flats are precisely the singletons $\{u\} \subset E$, and $A_{\{u\}}=\spn\{x_u\}$.  By Proposition \ref{pro:JS-colon-generator}, we have 
$$(J_S:x_t)_1=\spn\{x_u \mid u=t \text{ or } \cl(\{u,t\})\cap S\neq \varnothing\}\;.$$ 
But this is just $\spn\{x_u \mid u\in \Star{S}{t}\}$ since any two distinct points of a rank-two flat span that flat. 
Consequently, $J_{\Star{S}{t}}\subseteq J_S:x_t$, with equality if and only if $J_S:x_t$ is generated in degree one. 

Finally, Lemma \ref{lem:JS} gives $J_{\Star{S}{t}}=\bigoplus_{\substack{F\in \flats\\ F\cap \Star{S}{t}\neq \varnothing}} A_F$. Comparing this with the decomposition of $J_S:x_t$ in Proposition \ref{pro:JS-colon-generator}, noting $t\in \Star{S}{t}$, and recalling that each $A_F\not=0$ by \ref{Mgrading}, we see that the inclusion is strict if and only if there is a flat $F$ such that $F\cap\Star{S}{t}=\varnothing$, yet $\cl(F\cup\{t\})\cap S\neq\varnothing$.
\end{proof}

We illustrate the preceding definition and result with an example, which also serves to motivate the results in the remainder of this section.
\begin{exam}
Let $M$ be the simple matroid on $E=\{1,2,3,4,5\}$ consisting of five points on two intersecting lines, as illustrated below. 
\begin{center}
\begin{tikzpicture}[scale=1]
    \draw (-1.4,0) -- (1.4,0);
    \draw (0,-1.4) -- (0,1.4);

    \fill (-1,0) circle (2pt) node[below] {$3$};
    \fill (1,0) circle (2pt) node[below] {$2$};
    \fill (0,0) circle (2pt) node[below right] {$1$};
    \fill (0,1) circle (2pt) node[right] {$4$};
    \fill (0,-1) circle (2pt) node[right] {$5$};
\end{tikzpicture}
\end{center}
The rank function $\rho$ is defined as
\[
\rho(X) = \begin{cases}
    |X| & \text{if } |X| \leq 2, \\
    2 & \text{if $|X| \geq 3$ and all points lie on the same line,} \\
    3 & \text{if $|X| \geq 3$ and not all points lie on the same line.} 
\end{cases}
\]
It is straightforward to check that $\rho$ satisfies \tagRone, \tagRtwo, \tagRthree\ in Definition \ref{def:rank_function}.

The only rank-two flats are $\{2,4\}$, $\{2,5\}$, $\{3,4\}$, $\{3,5\}$, $\{1,2,3\}$, and $\{1,4,5\}$. In particular, $\{1,2,3\}$ is modular since it intersects every other rank-two flat. Thus
\[
\varnothing\subset \{1\}\subset \{1,2,3\}
\subset  E
\]
is an $M$-chain, and hence $M$ is supersolvable.
We refine these subsets of $E$ to obtain the following chain of monomial ideals of $A$:
$$0\subset J_{\{1\}}\subset J_{\{1,2\}}\subset J_{\{1,2,3\}}\subset J_{\{1,2,3,4\}}\subset J_E$$
In order to find the corresponding colon ideals, we first compute the $S$-star of $t$ for various $S$ and $t$:

\begin{gather*}
\Star{\varnothing}{1}=\{1\}\;;\quad \Star{\{1\}}{2}=\{1,2,3\}\;; \quad \Star{\{1,2\}}{3}=\{1,2,3\}\;;\\
\Star{\{1,2,3\}}{4}=E\;;\quad \Star{\{1,2,3,4\}}{5}=E
\end{gather*}
It now follows by verifying \eqref{eq:rank-two-detecting} in Theorem \ref{thm:linear-monomial-colon-ideal} that 
\begin{gather*}
0:x_1=(x_1)\;,\quad (x_1):x_2=(x_1,x_2,x_3)\;,\quad  (x_1,x_2):x_3=(x_1,x_2,x_3)\;,\\
(x_1,x_2,x_3):x_4=(x_1,\ldots,x_5)\;,\quad\text{and}\quad (x_1,\ldots,x_4):x_5=(x_1,\ldots,x_5)\;.
\end{gather*}
Thus the given chain of ideals is in fact a Koszul filtration. 
\end{exam}

\begin{defn}
A Koszul filtration for an Orlik--Solomon algebra consisting of ideals $J_S$ is called a \emph{monomial Koszul filtration}. Recall that a Gröbner flag is a chain of ideals $(0)\subset I_1\subset \cdots \subset I_n$ which is itself a Koszul filtration. A monomial Koszul filtration that is a Gröbner flag will be called a \emph{monomial Gröbner flag}.
\end{defn}

Combining the definition of a monomial Koszul filtration with Theorem \ref{thm:linear-monomial-colon-ideal}, we obtain the following characterization for simple matroids.

\begin{cor}\label{cor:char_monomialKF}
Let $M=(E,\rho)$ be a simple matroid. 
Then $A_M$ admits a monomial Koszul filtration if and only if there exists a family $\mathcal S\subseteq 2^E$ containing $E$ such that, for every nonempty $S\in\cS$, there exists $t\in S$ satisfying
\begin{enumerate}
    \item[(i)] $S\setminus\{t\}\in\cS$;
    \item[(ii)] The pair $(S\setminus\{t\},t)$ satisfies \eqref{eq:rank-two-detecting};
    \item[(iii)] $\Star{S\setminus \{t\}}{t}\in\cS$.
\end{enumerate}
\end{cor}
\begin{proof}
Since $M$ is simple, the assignment $S\mapsto J_S$ gives a bijection between subsets of $E$ and monomial ideals generated in degree one. The family $\{J_S \mid S\in \cS\}$ is a Koszul filtration if and only if $E\in \cS$, and for every nonempty $S\in \cS$ there exists $t\in S$ such that $S\setminus \{t\}\in \cS$ and $J_{S\setminus \{t\}}:x_t$ belongs to the family. By Theorem \ref{thm:linear-monomial-colon-ideal}, the last condition is equivalent to $(ii)$ and $(iii)$.
\end{proof}

\begin{rem}
An immediate consequence of Corollary \ref{cor:char_monomialKF} is that the existence of a monomial Koszul filtration is independent of the coefficient field.
\end{rem}

To establish a connection between supersolvability and monomial Gröbner flags, we first look at the relationship between modular flats and pairs $(S,t)$ satisfying \eqref{eq:rank-two-detecting}. 

\begin{lem}\label{lem:modular-flat-T}
Let $M=(E,\rho)$ be a simple matroid.
 Let $F$ be a modular flat, and $t\in E\setminus F$. 
For any subset $S$ with $F\subseteq S \subseteq \cl(F\cup \{t\})\setminus \{t\}$, one has
$$\Star{S}{t}=\cl(F\cup\{t\})\;.$$
\end{lem}

\begin{proof}
By definition, $F\cup\{t\}\subseteq\Star{F}{t}\subseteq\Star{S}{t}\subseteq \cl(F\cup\{t\})$. If $F\cup\{t\}$ is a flat, then we are done. Otherwise, we may take any $u\in \cl(F\cup \{t\})\setminus(F\cup\{t\})$.
By the modularity of $F$, we have
\begin{align*}
\rho(F\cap\cl(\{t,u\}))&=\rho(F)+\rho(\cl(\{t,u\}))-\rho(F\cup\cl(\{t,u\}))\\
&=\rho(F)+2-\rho(F\cup \cl(\{t\}))\\
&=\rho(F)+2-(\rho(F)+1)\\
&= 1.
\end{align*}
Thus there exists $s\in F\cap \cl(\{t,u\})$, and hence
$u\in\cl(\{s,t\})\subseteq\Star{F}{t}$.
Consequently, $\Star{F}{t}=\Star{S}{t}=\cl(F\cup\{t\})$.
\end{proof}

\begin{pro}\label{pro:modular-flat-good-pairs}
Let $F$ be a modular flat of a simple matroid $M=(E,\rho)$, and let ${t\in E\setminus F}$ such that $\cl(F\cup\{t\})$ is also modular. For any subset $S$ with $F\subseteq S\subseteq\cl(F\cup\{t\})\setminus \{t\}$, the pair $(S,t)$ satisfies \eqref{eq:rank-two-detecting}.
\end{pro}

\begin{proof}
By Lemma \ref{lem:modular-flat-T}, we have $\Star{S}{t}=\cl(F\cup \{t\})$. Thus to show that $(S,t)$ satisfies \eqref{eq:rank-two-detecting}, it suffices to prove that no flat $G$ of $M$ satisfies
\[
G\cap\cl(F\cup\{t\})=\varnothing
\quad\text{and}\quad
\cl(G\cup\{t\})\cap S\neq\varnothing.
\]
Suppose, for a contradiction, that such a flat $G$ exists.

Since $G\cap\cl(F\cup\{t\})=\varnothing$, we have
$t\notin G$ and hence $\rho(G\cup\{t\})=\rho(G)+1$.
Moreover, as $S\subseteq\cl(F\cup\{t\})\setminus \{t\}$ and
$\cl(G\cup\{t\})\cap S\neq\varnothing$, the flat
$\cl(F\cup\{t\})\cap\cl(G\cup\{t\})$
contains at least two distinct elements, namely $t$ and
some element of $S$. As $M$ is simple,
$
\rho(\cl(F\cup\{t\})\cap\cl(G\cup\{t\}))\geq 2.
$
Therefore, using the modularity of $\cl(F\cup\{t\})$ in the equalities of the second and fourth rows, we obtain
\begin{align*}
2 &\leq \rho(\cl(F\cup\{t\})\cap\cl(G\cup\{t\}))\\
&=\rho(\cl(F\cup\{t\}))+\rho(\cl(G\cup\{t\}))
  -\rho(F\cup G\cup\{t\})\\
&=\rho(\cl(F\cup\{t\}))+\rho(G)+1
  -\rho(\cl(F\cup\{t\})\cup G)\\
&=\rho(\cl(F\cup\{t\})\cap G)+1\\
&=\rho(\varnothing)+1\\
&=1,
\end{align*}
a contradiction.
\end{proof}

\begin{pro}\label{pro:good-pair-modular-extension}
Let $F$ be a modular flat of a simple matroid $M=(E,\rho)$, and let $t\in E\setminus F$. If the pair $(F,t)$ satisfies \eqref{eq:rank-two-detecting}, then $\cl(F\cup\{t\})$ is modular.
\end{pro}

\begin{proof}
Let $G$ be a flat such that $G\cap \cl(F\cup\{t\})=\varnothing$. In particular, note $t\not\in G$. Since $\Star{F}{t}=\cl(F\cup\{t\})$ by Lemma \ref{lem:modular-flat-T}, we have that \eqref{eq:rank-two-detecting} applied to the pair $(F,t)$ yields $\cl(G\cup\{t\})\cap F=\varnothing$. Then 
\begin{align*}
\rho(\cl(F\cup\{t\})\cup G) &=\rho(F\cup \cl(G\cup \{t\}))\\
&=\rho(F)+\rho(\cl(G\cup\{t\}))-\rho(\varnothing)\text{, by modularity of $F$,}\\
&=(\rho(F\cup\{t\})-1)+(\rho(G)+1)\text{, since $t\not\in F$, $t\not\in G$,}\\
&=\rho(\cl(F\cup\{t\}))+\rho(G).
\end{align*}
Therefore $\cl(F\cup\{t\})$ is modular.
\end{proof}

Putting these together we obtain a key part of our subsequent arguments:
\begin{thm}\label{thm:modular-flat-characterization}
Let $M=(E,\rho)$ be a simple matroid. For a modular flat $F$, and $t\in E\setminus F$ the following are equivalent.
\begin{enumerate}
    \item[(i)] The flat $\cl(F\cup\{t\})$ is modular.
    \item[(ii)] For every $S$ with $F\subseteq S\subseteq\cl(F\cup\{t\})\setminus \{t\}$, the pair $(S,t)$ satisfies \eqref{eq:rank-two-detecting}.
    \item[(iii)] The pair $(F,t)$ satisfies \eqref{eq:rank-two-detecting}.
\end{enumerate}
\end{thm}

\begin{proof}
The implication $(i)\Rightarrow(ii)$ follows from Proposition \ref{pro:modular-flat-good-pairs}, while $(ii)\Rightarrow(iii)$ is immediate by taking $S=F$. Finally, $(iii)\Rightarrow(i)$ follows from Proposition \ref{pro:good-pair-modular-extension}.
\end{proof}

We now aim to show that supersolvability of a simple matroid $M$ is equivalent to the existence of a monomial Gröbner flag for $A$. This provides a refinement of the combinatorial characterization due to Björner and Ziegler \cite[Theorem 2.8]{BZ91} and its algebraic formulation due to Peeva \cite[Theorem 4.3]{Pee03}, i.\,e., that supersolvability of $M$ is equivalent to the existence of a quadratic Gröbner basis for the defining ideal $I$ with respect to the natural coordinates and some term order (see also \cite[Theorem 3.7]{LMMP_2025}). 
Our Theorem \ref{thm:supersolvable-grobner-flag} below extends \cite[Theorem 5.2 $(i)\Rightarrow (iii)$]{Thi20} by allowing any coefficient field, and not restricting to matroids associated to hyperplane arrangements. 
We remark here that Example \ref{ex_rank5}, which provides an Orlik--Solomon algebra with a Gröbner flag although the matroid is not supersolvable, gives a counterexample to \cite[Theorem 5.2 $(ii),(iii)\Rightarrow(i)$]{Thi20}. 

Our results here show that monomial Gröbner flags of $A$ arise precisely by refining $M$-chains of $M$.

\begin{thm}\label{thm:supersolvable-grobner-flag}
Let $M=(E,\rho)$ be a supersolvable simple matroid with an $M$-chain
\[
\varnothing=F_0\subset F_1\subset\cdots\subset F_r=E.
\]
Then there exists a monomial Gröbner flag
\[
0=J_{S_0}
\subset J_{S_1}\subset\cdots
\subset J_{S_n}=J_E
\]
for $A_M$ where for each $S_j$ there is an $i$ such that $\cl(S_j)=F_i$.
\end{thm}

\begin{proof}
For each $i=1,\ldots,r$, index the elements of
$F_{i}\setminus F_{i-1}$ as $\{t_{i,1},\ldots,t_{i,{m_i}}\}$ and set
$S_{i,j}=F_{i-1}\cup\{t_{i,1},\ldots,t_{i,{j-1}}\}$
for $j=1,\ldots,m_i$. We shall prove that
\[
0=J_{S_{1,1}}\subset\cdots
\subset J_{S_{1,{m_1}}}
\subset J_{S_{2,1}}\subset\cdots
\subset J_{S_{2,{m_2}}}
\subset\cdots
\subset J_{S_{r,{m_r}}}\subset J_E
\]
is a monomial Gröbner flag of the Orlik--Solomon algebra $A_M$.

By definition, $S_{i,1}=F_{i-1}$ for $i=1,\ldots,r$. For each $i=1,\ldots,r$ and $j=1,\ldots,m_i$, we have
\[
F_{i-1}\subseteq S_{i,j}\subseteq
\cl(F_{i-1}\cup\{t_{i,j}\})\setminus \{t_{i,j}\}
=F_{i}\setminus \{t_{i,j}\}\;.
\]
Hence, Lemma \ref{lem:modular-flat-T} implies that
\[
\Star{S_{i,j}}{t_{i,j}}=\cl(F_{i-1}\cup\{t_{i,j}\})
=F_{i}=S_{{i+1},1}\;.
\]
Moreover, since $F_{i-1}$ and $F_{i}$ are modular,
Theorem \ref{thm:modular-flat-characterization} implies that the pair
$(S_{i,j},t_{i,j})$ satisfies \eqref{eq:rank-two-detecting}.
The result now follows from Theorem
\ref{thm:linear-monomial-colon-ideal}, which shows that $J_{S_{i,j}}:x_{t_{i,j}}=J_{F_i}$.
\end{proof}

\begin{thm}\label{thm:grobner-flag-m-chain}
Let $M=(E,\rho)$ be a simple matroid and suppose that
\[
0=J_{S_0}
\subset J_{S_1}\subset\cdots
\subset J_{S_n}=J_E
\]
is a monomial Gröbner flag of $A_M$. Then the distinct flats among
$\cl(S_0),\ldots,\cl(S_n)$ form an $M$-chain.
\end{thm}
\begin{proof}
For each $i=0,\ldots,n-1$, let $\{t_i\}=S_{i+1}\setminus S_i$.
By Theorem \ref{thm:linear-monomial-colon-ideal},
the pair $(S_i,t_i)$ satisfies \eqref{eq:rank-two-detecting}, and
$\Star{S_i}{t_i}=S_j$ for some $j>i$.

Since $S_0=\varnothing$ is a modular flat, we may apply Lemma \ref{lem:modular-flat-T} and Theorem \ref{thm:modular-flat-characterization} successively. Indeed, starting from a modular flat $S_i$, the condition on $(S_i,t_i)$ implies that $\cl(S_i\cup\{t_i\})$ is modular, while $\Star{S_i}{t_i}=S_j$ ensures that this flat occurs in the flag. Thus the distinct flats among $\cl(S_0),\ldots,\cl(S_n)$ are modular.
\end{proof}

\begin{cor}\label{cor:supersolvable-iff-monomial-grobner-flag}
A simple matroid is supersolvable if and only if its Orlik--Solomon algebra admits a monomial Gröbner flag.
\end{cor}
\begin{proof}
The result follows directly from Theorems \ref{thm:supersolvable-grobner-flag} and \ref{thm:grobner-flag-m-chain}.
\end{proof}

For any matroid, the ground set $E$, the rank-zero flat $\cl(\varnothing)$, and all rank-one flats are always modular \cite[Section 6.9]{Oxley2011}. In particular, matroids of rank at most two are always supersolvable. We end this section with the observation that for rank three matroids, simply the existence of a monomial Koszul filtration (not just a monomial Gröbner flag!) implies supersolvability.

\begin{cor}\label{cor:monomial-koszul-filtration-implies-supersolvable}
A simple matroid of rank three is supersolvable if the Orlik--Solomon algebra has a monomial Koszul filtration.
\end{cor}

\begin{proof}
It suffices to show that $M$ has a modular flat of rank two.
Let $\cF$ be a monomial Koszul filtration of $A$. Then there exist distinct elements $s,t\in E$ such that $J_{\{s\}}$, $J_{\{s,t\}}$, and $J_{\{s\}}:x_t$ belong to $\cF$.
By Theorem \ref{thm:linear-monomial-colon-ideal}, the pair $(\{s\},t)$ satisfies \eqref{eq:rank-two-detecting}. Hence, Theorem \ref{thm:modular-flat-characterization} implies that $\cl(\{s,t\})$ is a modular flat of rank two.\end{proof}
In fact we will show in Section \ref{sec_81pt} that the \emph{monomial} assumption here is necessary.

\section{Non-supersolvable examples with monomial Koszul filtrations}\label{sec_rank4and5}
\noindent
The examples given recently in \cite{LLM26} resolve a classic question of Shelton and Yuzvinsky \cite{SY97}: namely, Koszulness of the Orlik--Solomon algebra need not imply supersolvability of the underlying matroid. A natural refinement of this question is: does the existence of a Koszul filtration imply supersolvability? We answer this question here by showing that even the existence of a monomial Koszul filtration for an Orlik--Solomon algebra need not imply supersolvability.

We start by showing that the rank 5 matroid $M$ considered by Tsujie \cite[Example 4.12]{Tsu20}, also considered in \cite[Example 5.14]{LLM26}, gives an example for which $A_M$ has a monomial Koszul filtration but $M$ is not supersolvable. Moreover, we show that $A_M$ has a Gröbner flag (but no monomial Gröbner flag), and is also G-quadratic.

\begin{exam}\label{ex_rank5}
Let $M$ be the matroid from \cite[Example 5.14]{LLM26}. 
This matroid is represented by the $5\times 13$ matrix 
$$
\left(
\begin{array}{@{}*{15}c@{}}
1&0&0&-1&-1&0 &0&0&0&-1&-1&0 &0\\
0&1&0&1 &0 &1 &1&0&0&0 &0 &0 &0\\
0&0&1&0 &1 &-1&1&0&0&0 &0 &0 &0\\
0&0&0&0 &0 &0 &0&1&0&1 &0 &1 &1\\
0&0&0&0 &0 &0 &0&0&1&0 &1 &-1&1
\end{array}
\right)
$$
over $\Q$, meaning that the ground set is the set of columns and the rank of a subset of columns is the rank of their span.
The matroid $M$ is not supersolvable by \cite[Example 4.12]{Tsu20}. However, we show that the Orlik--Solomon algebra $A_M$ has a monomial Koszul filtration. We use the Macaulay2 package \cite{M2Matroid} to construct $A_M$, and the Macaulay2 package \cite{KoszulFiltrationsM2} to produce a monomial Koszul filtration for $A_M$ with 1344 ideals. The computation displayed below runs on Macaulay2 version 1.26.11 \cite{M2}. 
{\footnotesize
\begin{Verbatim}[samepage=true]
i1 : needsPackage "KoszulFiltrations";
i2 : needsPackage "Matroids";
i3 : M= matroid matrix {{1,0,0,-1,-1,0,0,0,0,-1,-1,0,0},{0,1,0,1,0,1,1,0,0,0,0,0,0},
    {0,0,1,0,1,-1,1,0,0,0,0,0,0},{0,0,0,0,0,0,0,1,0,1,0,1,1},
    {0,0,0,0,0,0,0,0,1,0,1,-1,1}};
o3 = a "matroid" of rank 5 on 13 elements
o3 : Matroid
i4 : J=idealOrlikSolomonAlgebra(M, Variable=>"x");
\end{Verbatim}
}
The defining ideal $J$ of the Orlik--Solomon algebra is 
\[
\begin{split}
J= (&x_{8}x_{11}-x_{8}x_{12}+x_{11}x_{12},\,x_{7}x_{11}-x_{7}x_{12}+x_{11}x_{12},\, x_{9}x_{10}-x_{9}
     x_{11}+x_{10}x_{11},\\
     &x_{7}x_{8}-x_{7}x_{12}+x_{8}x_{12},\,x_{0}x_{8}-x_{0}x_{10}+x_{8}x_{10},\,x_{0}x_{7}-x_{0}x_{9}+
     x_{7}x_{9},\\
     &x_{2}x_{5}-x_{2}x_{6}+x_{5}x_{6},\,x_{1}x_{5}-x_{1}x_{6}+x_{5}x_{6},\,x_{3}x_{4}-x_{3}x_{5}+x_{4}x_{5},\\
     &x_{1}x_{2}-x_{1}x_{6}+x_{2}x_{6},\,x_{0}x_{2}-x_{0}x_{4}+x_{2}x_{4},\,x_{0}x_{1}-x_{0}x_{3}+x_{1}x_{3})
\end{split}
\]

{\footnotesize
\begin{Verbatim}[samepage=true]
i5 : R = ring J/J;
i6 : KF1 = findKoszulFiltration(R,gens R);
i7 : #KF1
o7 = 1344
\end{Verbatim}
}
The above computation produces the maximal Koszul filtration consisting of ideals generated by variables.
In fact, contained in this filtration, there is a monomial Koszul filtration consisting of only 15 ideals. This is verified in the following computation.
{\footnotesize
\begin{Verbatim}[samepage=true]
i8 : L1 = {x_1,x_2,x_5,x_6,x_3,x_4,x_7,x_8,x_11,x_12,x_0,x_9,x_10};
i9 : KF2 = for i from 1 to 13 list ideal(take(L1,i));
i10 : KF2 = KF2 | {ideal(0_R)} | {ideal(x_0..x_6)};
i11 : #KF2
o11 = 15
i12 : isKoszulFiltration(R,KF2)
o12 = true
\end{Verbatim}
}
Note that this is not a Gröbner flag.  Indeed $A_M$ does not have a monomial Gröbner flag by Corollary \ref{cor:supersolvable-iff-monomial-grobner-flag}, as $M$ is not supersolvable. 
The algebra $A_M$ actually does have a Gröbner flag, but one must consider more general linear forms. 
{\footnotesize
\begin{Verbatim}[samepage=true]
i13 : L2 = {x_1-x_2, x_1-x_5, x_1-x_6, x_0-x_1, x_0-x_3, x_0-x_4, x_7-x_8, x_7-x_11,
           x_7-x_12, x_0-x_7, x_0-x_9, x_0-x_10, x_0};
i14 : KF3 = for i from 1 to 13 list ideal(take(L2,i));
i15 : KF3 = KF3 | {ideal(0_R)};
i16 : #KF3
o16 = 14
i17 : isKoszulFiltration(R,KF3)
o17 = true
\end{Verbatim}
}
Although $G$-quadraticity now follows from \cite[Proposition 4.2]{Thi20}, we give an explicit change of variables to show that $A_M$ is G-quadratic.
The change of variables here mirrors that used in the proof of \cite[Theorem 2.4]{CRV2001}.
{\footnotesize
\begin{Verbatim}[samepage=true]
i18 : S = QQ[reverse(y_0..y_12),SkewCommutative => true, MonomialOrder => GRevLex];
i19 : G = map(S,ring J,{y_12, y_12-y_3, y_12-y_0-y_3, y_12-y_4, y_12-y_5, 
        y_12-y_1-y_3,y_12-y_2-y_3, y_12-y_9, y_12-y_6-y_9, y_12-y_10, y_12-y_11,
        y_12-y_7-y_9, y_12-y_8-y_9});
i20 : J1 =  G(J);
i21 : unique degrees ideal gens gb J1
o21 = {{2}}
\end{Verbatim}
}
\end{exam}

It is natural to ask whether one can find similar behaviour in matroids of smaller rank. The next example constructs a rank four non-supersolvable matroid $M$ such that $A_M$ has a monomial Koszul filtration.

\begin{exam}\label{ex_rank4}
Let $M$ be the matroid over $\Q$ represented by the columns of the matrix
$$
\left(
\begin{array}{@{}*{15}c@{}}
1&0&0&0&1&1&1&0&0&0&1&0&0&0&1\\
0&1&0&0&1&0&0&1&1&0&-1&1&1&0&2\\
0&0&1&0&0&1&0&1&0&1&0&-1&0&1&0\\
0&0&0&1&0&0&1&0&1&1&0&0&-1&-1&0
\end{array}
\right).
$$
Then $M$ is a rank four simple matroid on 15 points. 
We claim that contraction by the last column and then simplifying yields a matroid isomorphic to the non-supersolvable rank three matroid in \cite[Example 3.5]{LLM26}. Indeed, following the method of \cite[Example 3.2.7]{Oxley2011}, we pivot on the first entry of the last column: row reduce the second row minus twice the first row, then remove the first row and last column to obtain the matrix
$$
\left(
\begin{array}{@{}*{15}c@{}}
-2&1&0&0&-1&-2&-2&1&1&0&-3&1&1&0\\
0&0&1&0&0&1&0&1&0&1&0&-1&0&1\\
0&0&0&1&0&0&1&0&1&1&0&0&-1&-1
\end{array}
\right).
$$
Columns $1$, $2$, $5$, and $11$ represent parallel elements in the matroid. Thus we simplify the corresponding matroid by removing columns $1$, $5$, and $11$. The remaining matroid is represented by the matrix
$$
\left(
\begin{array}{@{}*{15}c@{}}
1&0&0&-2&-2&1&1&0&1&1&0\\
0&1&0&1&0&1&0&1&-1&0&1\\
0&0&1&0&1&0&1&1&0&-1&-1
\end{array}
\right).
$$
These columns can be represented by $z,y,x,y-2z,x-2z,z+y,z+x,y+x,z-y,z-x,y-x$ which, up to nonzero scalar multiples, are precisely the linear forms defining the matroid in \cite[Example 3.5]{LLM26}. Now, as contraction and simplification preserve supersolvability by \cite[Proposition 3.2(i)]{Sta72} (see also \cite[Proposition 2.8]{LLM26}), the original rank four matroid $M$ is also non-supersolvable. However, the following Macaulay2 computation shows that it has a monomial Koszul filtration.

{\footnotesize
\begin{Verbatim}[samepage=true]
i22 : M = matroid matrix{{1,0,0,0,1,1,1,0,0,0,1,0,0,0,1},
          {0,1,0,0,1,0,0,1,1,0,-1,1,1,0,2}, {0,0,1,0,0,1,0,1,0,1,0,-1,0,1,0},
          {0,0,0,1,0,0,1,0,1,1,0,0,-1,-1,0}};
i23 : J = idealOrlikSolomonAlgebra(M);
i24 : R = ring J/J;
i25 : KF4 = findKoszulFiltration(R,gens R);
i26 : #KF4
o26 = 1982
\end{Verbatim}
}
\end{exam}

As we saw in Corollary \ref{cor:monomial-koszul-filtration-implies-supersolvable}, the matroid in Example \ref{ex_rank4} has the smallest possible rank where we can obtain a monomial Koszul filtration for $A_M$ even though $M$ is not supersolvable.

The following is an example of a non-supersolvable matroid whose Orlik--Solomon algebra does not have a Koszul filtration, despite being Koszul.
\begin{exam}\label{ex:koszul-no-KF}
Let $M$ be the simple rank three matroid considered in
\cite[Example 3.5]{LLM26}, represented over $\mathbb Q$
by the columns of the matrix
\[
\left(
\begin{array}{@{}*{11}c@{}}
1 & 1  & 1 & 0 & 1  & 1  & 1 & 0  & 0 & 0  & 0\\
0 & -1 & 1 & 1 & 0  & 0  & 0 & 1  & 1 & 1  & 0\\
0 & 0  & 0 & 0 & -2 & -1 & 1 & -1 & 1 & -2 & 1
\end{array}
\right)
\]
It follows from \cite[Example 3.5 and footnote 9]{LLM26} that the
Orlik--Solomon algebra $A$ over $\F_2$
is Koszul. We claim, however, that $A$ does not admit
a Koszul filtration.

By Theorem \ref{thm:reducedKF},  it suffices to show that the reduced Orlik--Solomon algebra $\bbar{A}$ has no Koszul filtration. We will show that there is no nonzero element $v\in\overline A_1$ such that $\operatorname{ann}_{\overline A}(v)$ is generated
in degree one. Since $\overline A$ is defined over a finite field, we can explicitly compute $\operatorname{ann}_{\overline A}(v)$ for all $v\in \overline{A}_1$ in Macaulay2. 
We first define the matroid and the Orlik--Solomon algebra.
{\footnotesize
\begin{Verbatim}[samepage=true]
i27 : M = matroid matrix {{1,1,1,0,1,1,1,0,0,0,0},
           {0,-1,1,1,0,0,0,1,1,1,0}, {0,0,0,0,-2,-1,1,-1,1,-2,1}};  
i28 : J = idealOrlikSolomonAlgebra(M, CoefficientRing => ZZ/2, Variable=>"x");
i29 : A = ring J/J;
\end{Verbatim}
}
By Proposition \ref{pro:ker_decomp} the reduced Orlik--Solomon algebra $\bbar A$ is isomorphic to $A/(u)$ where $u$ can be taken to be one of the variables.
{\footnotesize
\begin{Verbatim}[samepage=true]
i30 : B = A/ideal(A_0)
\end{Verbatim}
}
Finally, we list all linear forms and list their respective annihilators. Examining the list of annihilators shows that they all have at least one minimal generator of degree $2$.  
{\footnotesize
\begin{Verbatim}[samepage=true]
i31 : subs = drop(subsets(toList(1..10)),1);
i32 : polys = apply(subs, s -> sum apply(s, i -> x_i));
i33 : anns = toList apply(polys,i-> trim ann(i));
i34 : degs = unique apply(anns, a -> degrees a);
i35 : unique apply(degs, i-> isMember({2},i))
o35 = {true}
\end{Verbatim}
}
\end{exam}

\section{Rank three non-supersolvable example with Koszul filtration}\label{sec_81pt} 
\noindent
In this section, we present an example of a rank three matroid that is non-supersolvable yet its Orlik--Solomon algebra has a Koszul filtration. 

\begin{exam}\label{ex_81pt}
We follow a construction in \cite[Example 3.6]{Moorhouse2007} of a family of so-called ``André planes" in order to construct a family of simple rank three matroids.
Let $q$ be a power of an odd prime number and let $S=\{x^2 \mid x\in \F_{q^2}\}$ be the set of squares in $\F_{q^2}$. Define the following binary operation $\circ$ on $\F_{q^2}$ by
\[ x\circ y=
\begin{cases}
xy,& y\in S\\
x^qy,& y\in \F_{q^2}\setminus S
\end{cases}
\]
Set $E=\mathbb{F}_{q^2}\times \mathbb{F}_{q^2}$. We aim to define a rank three matroid $M_q$ with ground set $E$. 

For $a\in \F_{q^2}\cup\{\infty\}$ and $b\in \F_{q^2}$, consider the subsets
$$L_{a,b}\colonequals \begin{cases}
\{(x,(x\circ a)+b) \mid x\in \mathbb{F}_{q^2}\} & \text{if $a\not=\infty$}\\
\{(b,y) \mid y\in \mathbb{F}_{q^2}\} & \text{if $a=\infty$}
\end{cases}$$
of $E$. Together, the $q^4$ sets $L_{a,b}$ for $a,b\in\F_{q^2}$ form the ``non-vertical lines" and the $q^2$ sets $L_{\infty,b}$ form the ``vertical lines" of the corresponding plane. We need an observation about these sets:
\begin{enumerate}
\item[($\dagger$)] Any two distinct points of $E$ belong to a unique set $L_{a,b}$.
\end{enumerate}
This follows from the first axiom of the definition of an affine plane in \cite{Moorhouse2007}, but we give an elementary argument here. Let $(x,y),(u,v)\in E$ be two distinct points. If $x=u$, then both points lie on the vertical line $L_{\infty,x}$, and no other line contains both points. Assume $x \ne u$. By definition they both belong to the same non-vertical line $L_{a,b}$ if and only if
\[
\begin{cases}
  y=(x\circ a)+b\\
  v=(u\circ a)+b\;.
\end{cases}
\]
Since $\F_{q^2}$ has prime characteristic, $x^q-u^q=(x-u)^q$, so $(x\circ a)-(u\circ a)= (x-u)\circ a$.
Hence we seek $a$ and $b$ such that $y- x\circ a= b$ and $y-v=(x-u)\circ a$.
Let
\[ a =
\begin{cases}
(x-u)^{-1}(y-v),& \text{if }(x-u)^{-1}(y-v)\in S\\
(x-u)^{q^2-1-q}(y-v),& \text{if }(x-u)^{-1}(y-v)\in \F_{q^2}\setminus S\;.
\end{cases}
\]
Note that since $q$ is odd, $(x-u)^{-1}(y-v)$ is a square if and only if 
\[(x-u)^{q^2-1-q}(y-v)=(x-u)^{q^2-q}((x-u)^{-1}(y-v)) \ \ \  \text{is a square.}\]
 Hence $a$ is a square if and only if $(x-u)^{-1}(y-v)$ is. 

We confirm that this definition of $a$ satisfies that $y-v=(x-u)\circ a$. If $a\in S$, then \[(x-u)\circ a=(x-u)(x-u)^{-1}(y-v)=(y-v),\]
and if $a\notin S$, then 
\[(x-u)\circ a=(x-u)^q(x-u)^{q^2-1-q}(y-v)=(x-u)^{q^2-1}(y-v)=(y-v).\]

To check uniqueness, assume that there exists another solution $a' \neq a$ such that $(x-u)\circ a'=(y-v)$. By the definition of $\circ$, if $a' \in S$ then
$$a'=(x-u)^{-1}(y-v),$$
and if  $a' \notin S$ then
$$a'=((x-u)^{-1})^q(y-v)=(x-u)^{q^2-1-q}(y-v) $$
which is precisely the definition of $a$, so $a'=a$.
Thus we conclude that both $a$ and $b$ can be uniquely determined by the two points $(x,y)$ and $(u,v)$, and in particular they define the line $L_{a,b}$.

We define a rank function $\rho:2^E\to \Z$ as follows.
\[
\rho(X)=\begin{cases}
0 & \text{if $X=\varnothing$}\\
1 & \text{if $|X|=1$}\\
2 & \text{if $|X|>1$ and $X$ is contained in some line $L_{a,b}$}\\ 
3 & \text{if $|X|>1$ and $X$ is not contained in any one line $L_{a,b}$} 
\end{cases}\]
In particular, by ($\dagger$) we have that if $\rho(X)=3$ then $|X|\geq 3$.

We now argue that $\rho$ satisfies the rank axioms of Definition \ref{def:rank_function}.
Axiom \tagRone\ holds by definition, i.e., $0\leq \rho(X)\leq|X|$ for every $X$. For \tagRtwo, let $X\subseteq Y\subseteq E$ and argue that $\rho(X)\leq \rho(Y)$. If $\rho(Y)\leq 1$ then $|Y|\leq1$, and either $X=Y$ or $X=\varnothing$, both of which satisfy $\rho(X)\leq \rho(Y)$. If $\rho(Y)=2$, then $Y$ is contained in some $L_{a,b}$ and hence $X$ is also; in particular $\rho(X)\leq\rho(Y)$. Finally, if $\rho(Y)=3$, then $\rho(X)\leq 3$ by definition. Thus \tagRtwo\ holds.

It remains to verify \tagRthree, that is, the inequality $\rho(X\cap Y)+\rho(X\cup Y)\leq \rho(X)+\rho(Y)$ holds for all $X,Y$. First observe that this inequality holds trivially if $X$ or $Y$ has rank zero or three. Without loss, assume $\rho(X)\leq \rho(Y)$. If $\rho(X)=1$, then $X$ is a single point. The inequality holds trivially if $X\cap Y=\varnothing$. Otherwise, $X\cap Y=X$ hence $X\cup Y=Y$, and again the inequality holds. Finally, say $\rho(X)=\rho(Y)=2$. The only potential problem is if $\rho(X\cup Y)=3$. But this means that $X$ and $Y$ belong to two different lines. By ($\dagger$), $X\cap Y$ is at most a single point, i.e., $\rho(X\cap Y)\leq 1$, and so the inequality holds. Thus \tagRthree\ holds.

It now follows that $M_q=(E,\rho)$ is a simple matroid having rank three. It also follows from the definition of $\rho$ that the flats of $M_q$ are precisely the empty set, the singletons, the sets $L_{a,b}$, and the ground set $E$. Indeed, the sets $L_{a,b}$ are the maximal subsets of rank two.
\end{exam}

\begin{pro}\label{81pt_nonSS}
Let $q$ be a power of an odd prime. The matroid $M_q$ constructed in Example \ref{ex_81pt} is not supersolvable. 
\end{pro} 

\begin{proof}
Since $M_q$ has rank three, supersolvability requires the existence of a rank-two modular flat. Recall that a flat $F\in\flats$ is modular if
\[\rho(F\cap G)+\rho(F\cup G)=\rho(F)+\rho(G)\]
for all $G\in\flats$. Every rank-two flat is of the form $L_{a,b}$.
Suppose $F=L_{a,b}$ for some $a,b\in \F_{q^2}$. Take any $c\in \F_{q^2}\setminus \{b\}$ and set $G=L_{a,c}$. Then $F\cap G=\varnothing$, since $x\circ a+b\not= x\circ a+c$ for every $x\in\F_{q^2}$. Similarly, if $F=L_{\infty,b}$, then take $G=L_{\infty,c}$ for some $c\in \F_{q^2}\setminus \{b\}$. Again, $F\cap G=\varnothing$. In either case,
$$\rho(F\cap G)+\rho(F\cup G)=0+3<2+2=\rho(F)+\rho(G)$$
so $F$ is not modular. We conclude that $M_q$ has no modular rank-two flat and is therefore not supersolvable.
\end{proof}
We now pick the smallest member of this family of matroids, that is when $q=3$, and show that its Orlik--Solomon algebra has a Koszul filtration. 

\begin{pro}\label{prop:81pt}
The Orlik--Solomon algebra over $\F_9$ of the matroid $M_3$ in Example \ref{ex_81pt} has a Koszul filtration.
\end{pro}

\begin{proof}
The matroid $M_3$ has ground set $E=\F_9 \times \F_9$ which has 81 elements.
Let $A$ be the Orlik--Solomon algebra over $\F_9$ of $M_3$ and $\overline{A}$ its reduced Orlik--Solomon algebra (see Section \ref{sec_OSalg}).   
By Theorem \ref{thm:reducedKF}, it suffices to show that the reduced Orlik--Solomon algebra $\bbar{A}$ has a Koszul filtration.
Since $\bbar{A}_1=\ker(\partial: A_1\rightarrow A_0)$, we have
\[\bbar{A}_1=\left\{\sum_{i \in E}a_ix_i \ \middle\vert\  \sum_{i \in E}a_i=0\right\}\]
where the $x_i$'s are the generators of $A$ and the $a_i$'s are in $\F_9$.

Let 
\begin{equation}\label{cdef}
C=\left\{\sum_{i \in E}c_ix_i \ \middle\vert \  \sum_{i \in F}\!\!c_i=0\ \text{ for every rank-two flat }F\in \flats\right\}.
\end{equation}
Note that the rank-two flats $L_{\infty,b}$ for $b \in \F_9$ form a partition of $E$. Thus for any member $\sum_{i \in E} c_ix_i$ of $C$ we have 
\[
\sum_{i \in E} c_i = \sum_{b \in \F_9} \left( \sum_{i \in L_{\infty,b}} c_i \right) =0 
\]
and hence $C\subseteq \bbar{A}_1$. By Proposition \ref{pro:Ckf}, if  $C\bbar{A}_1=\bbar{A}_2$ and $C^2=0$ then 
\[\mathcal{F}=\{(U) \mid U\subseteq C\}\cup \{(W) \mid C\subseteq W\subseteq \bbar{A}_1\}\]
 is a Koszul filtration for $\bbar A$.

We verify these two conditions computationally using Macaulay2 \cite{M2}. We first construct the ground set of the matroid $M_3$. 
{\footnotesize
\begin{Verbatim}[samepage=true]
i1 : F = GF(9, Variable=>t);
i2 : FF = {0} | for i from 1 to 8 list t^i;
i3 : S =unique apply(FF,a-> a^2);
i4 : E = FF**FF;
\end{Verbatim}
}
We proceed to define the binary operation $\circ$ and the rank-two flats. 
 {\footnotesize
\begin{Verbatim}[samepage=true]
i5 : circ = (x,y)->(
    if member(y,S) then return x*y;
    return x^3*y); 
i6 : L = (a,b) -> for x in FF list (x,circ(x,a)+b);
i7 : Linf = (b) -> for y in FF list (b,y);
i8 : FlatsL = for X in FF**FF list L(X#0,X#1);
i9 : FlatsLinf = for b in FF list Linf(b);
i10 : Flats = FlatsL | FlatsLinf;
\end{Verbatim}
}
We then encode the rank-two flats in a matrix \texttt{FlatsMatrix}. Each column in \texttt{FlatsMatrix} corresponds to an element of the ground set and each row corresponds to a rank-two flat. The entry $1$ represents the inclusion of the element represented by the column in the rank-two flat represented by the row, and conversely the entry $0$ represents the exclusion of that element.

{\footnotesize
\begin{Verbatim}[samepage=true]
i11 : FlatsIndex = for f in Flats list flatten for ff in f list 
       positions(E, x->(x==(ff)));
i12 : FlatsMatrix = matrix for f in FlatsIndex list for i to 80 list if member(i,f) 
      then 1_F else 0_F;
\end{Verbatim}
}
By construction, the kernel of the matrix consists exactly of the coefficient vectors of the members of $C$. 

{\footnotesize
\begin{Verbatim}[samepage=true]
i13 : C = gens kernel FlatsMatrix;
\end{Verbatim}
}

Next we let $R$ be the exterior algebra over $\F_9$ on $81$ variables and construct an ideal 
\[
I=\big(\partial(x_S)\mid S\subseteq E \text{ is a circuit of $M_3$ and } |S|=3 \big).
\]
Note that the ideal $I$ has the same degree two generators as the ideal $I_{M_3}$ defining the Orlik--Solomon algebra $A_{M_3}$, but $I_{M_3}$ could \emph{a priori} also have necessary generators of higher degree. The two algebras $A=R/I$ and $A_{M_3}$ are therefore identical up to degree 2, and the higher graded components will not be used in the following computation.

{\footnotesize
\begin{Verbatim}[samepage=true]
i14 : R = F[x_0..x_80,SkewCommutative=>true]
i15 : D = (F)->(
          S:=support(F);
          k:=length S;
          return sum for j from 0 to k-1 list (-1)^j *product drop(S,{j,j}));
i16 : Circuits = flatten for f in FlatsIndex list subsets(f,3);
i17 : CircuitsMon = for c in Circuits list product (gens R)_c;
i18 : I = ideal for c in CircuitsMon list D(c);
i19 : A=R/I;
\end{Verbatim}
}
We now translate the matrix $C$ into an ideal generated by linear forms in $A$ as per \eqref{cdef}, and compute $C^2$.
{\footnotesize
\begin{Verbatim}[samepage=true]
i20 : setC=ideal((basis(1,A))*C);
i21 : trim setC^2
o21 = ideal ()
o21 : Ideal of A
\end{Verbatim}
}
The computation returns the zero ideal, showing that $C^2=0$. It remains to verify that $C\bbar{A}_1=\bbar{A}_2$. We first compute the product of $C$ and the ideal generated by $\bbar{A}_1$.
{\footnotesize
\begin{Verbatim}[samepage=true]
i22 : Abar1 = ideal for i from 1 to 80 list (x_0-x_i);
i23 : numgens trim (setC*Abar1)
o23 = 640
\end{Verbatim}
}
The resulting ideal has $640$ minimal generators. By Proposition \ref{pro:ker_decomp} we have $\dim(\bbar{A}_2)=\dim(A_2)-\dim(\bbar{A}_1)$. As $\dim(\bbar{A}_1)=80$ this is computed as follows.
{\footnotesize
\begin{Verbatim}[samepage=true]
i24 : hilbertFunction(2,A) -80
o24 = 640
\end{Verbatim}
}
Since $C\bbar{A}_1$ and $\bbar{A}_2$ both have dimension $640$ we conclude that $C\bbar{A}_1=\bbar{A}_2$.

Hence, we conclude that $C$ fulfills the requirements of Proposition \ref{pro:Ckf} and thus the reduced Orlik--Solomon algebra of $M_3$ has a Koszul filtration. By Theorem \ref{thm:reducedKF}, this implies that the Orlik--Solomon algebra of $M_3$ with coefficient field $\F_9$ also has a Koszul filtration.
\end{proof}

\begin{rem}
The Orlik--Solomon algebra associated to the matroid in Example \ref{ex_81pt} does not have a monomial Koszul filtration. Indeed, if it did, then since the matroid has rank three, Corollary \ref{cor:monomial-koszul-filtration-implies-supersolvable} would imply that it is supersolvable, contradicting Proposition \ref{81pt_nonSS}.
\end{rem}

\section*{AI usage}
AI tools were used in this project, but this paper is the result of our own work.

\bibliographystyle{amsplain}\bibliography{references.bib}

\end{document}